\documentclass[11pt,letterpaper]{article}
\usepackage[hmargin=1.02in,vmargin=.95in,headheight=14pt,headsep=16pt]{geometry}
\usepackage[T1]{fontenc}
\usepackage{lmodern,amsmath,amssymb,amsthm,microtype,xcolor,graphicx,tikz}
\definecolor{ink}{RGB}{22,51,71}
\definecolor{sea}{RGB}{18,107,116}
\definecolor{rustfig}{RGB}{174,65,24}
\usepackage[hidelinks,bookmarksnumbered=true]{hyperref}
\hypersetup{pdftitle={Interior hot spots in three dimensions: four, three and two semicircular fins},
 pdfauthor={Rami Atar and Krzysztof Burdzy}}
\newtheorem{theorem}{Theorem}
\newtheorem{lemma}{Lemma}
\newtheorem{proposition}{Proposition}
\newcommand{\R}{\mathbb R}
\newcommand{\sph}{\mathbb S^2}
\newcommand{\eps}{\varepsilon}
\newcommand{\dist}{\operatorname{dist}}
\newcommand{\dS}{\,d\sigma}
\newcommand{\dmu}{\,d\mu}
\newcommand{\Om}{\Omega_\eps}
\newcommand{\ue}{u_\eps}
\newcommand{\leps}{\lambda_\eps}
\newcommand{\E}{\mathbb E}
\theoremstyle{remark}
\newtheorem{remark}{Remark}

\title{Interior hot spots in three dimensions:\\
four, three and two semicircular fins}
\author{Rami Atar\thanks{Viterbi Faculty of Electrical and Computer Engineering, Technion--Israel Institute of Technology, Haifa, Israel. E-mail: \texttt{rami@technion.ac.il}.}
\and Krzysztof Burdzy\thanks{Department of Mathematics, University of Washington, Seattle, WA 98195, USA. E-mail: \texttt{burdzy@uw.edu}.}}
\date{December 28, 2026}

\begin{document}
\maketitle

\begin{abstract}
We construct three starlike Lipschitz domains in $\R^3$ on which the first
positive Neumann eigenvalue is simple and a corresponding eigenfunction
attains its maximum only in the interior. (1) The first example is the union of
a ball and two thin constant-thickness perpendicular circular slabs
with ten times the ball radius.
(2) The second example is the union of
a ball and three thin variable-thickness semicircular fins. In these cases, the maximum is at the center of the ball. (3) The third example is a single variable-thickness circular slab. Here both extrema are attained at unique interior points, none of which is the center of symmetry. 
\end{abstract}

\section{Human commentary}

ChatGPT and Claude were used extensively in the research leading to this paper and in the preparation of the manuscript. The authors assume full responsibility for its contents. No Lean certificate is available at this time.

\section{Introduction}\label{sec:intro}
Let $\Omega$ be a bounded Lipschitz domain and let $u$ be a real
eigenfunction corresponding to the first positive Neumann eigenvalue
$\lambda$ of $-\Delta$ on $\Omega$. Thus $u\in H^1(\Omega)$ and
\[
 \int_\Omega\nabla u\cdot\nabla v\,dx=\lambda\int_\Omega uv\,dx,
 \qquad v\in H^1(\Omega).
\]
We use the continuous version of $u$ on $\overline\Omega$
\cite{Nittka}. The hot spots conjecture of Rauch \cite{Rauch}, in
its non-strict form, asserts that
\[
 \max_{\overline\Omega}u=\max_{\partial\Omega}u,\qquad
 \min_{\overline\Omega}u=\min_{\partial\Omega}u .
\]

Burdzy and Werner \cite{BW} disproved the conjecture for a planar
domain with two holes. Bass and Burdzy \cite{BassBurdzy} gave
examples with both extrema in the interior, and Burdzy
\cite{BurdzyOneHole} constructed a planar example with one hole.
For positive results in the plane see Jerison and Nadirashvili
\cite{JerisonNadirashvili} and Atar and Burdzy \cite{AtarBurdzy}.
Ba\~nuelos \cite{Banuelos26} proved the result for bounded simply
connected planar Lipschitz domains, using the theorem for smooth
domains cited there. In high dimensions even convexity does not
suffice \cite{deDiosPont}.

In \cite{AtarBurdzyV1} we constructed a starlike domain in $\R^3$
with a unique hot spot at the origin. The construction used an
increasingly fine subdivision of the sphere.
The present research was inspired by Manson's examples presented in
\cite{Manson1,Manson2}. He obtained numerical evidence for interior
hot spots in polyhedra formed by adjoining two or three thin, mutually
perpendicular square plates to a cube. In the present examples
the number of fins is fixed. In the simplest example two perpendicular planes
through the center of a ball give the four fins. One can also
destroy all the symmetries of this example while keeping the hot
spot at the centroid and at the center of the largest inscribed
ball. With two fins it is possible to have both extrema in the
interior.

Write $B(x,q)$ for the open ball of radius $q$ about $x$.
We say that $\Omega$ has no bottlenecks if a ball contained in
$\Omega$ can be moved continuously to any other position in $\Omega$
without changing its radius. Equivalently, for every $q>0$,
\[
 \{x\in\Omega:\dist(x,\Omega^c)\ge q\}
 \quad\text{is empty or path connected}.
\]
In the examples below we can arrange that every such ball can
be moved along a line segment to the origin. More precisely,
\begin{equation}\label{nb}
 \dist(\theta x,\Om^c)\ge\dist(x,\Om^c)
 \qquad (x\in\Om,\ 0\le\theta\le1).
\end{equation}
Thus $B(x,q)\subset\Om$ implies $B(\theta x,q)\subset\Om$ for
$0\le\theta\le1$. We use $\Om$ for the domain under
consideration, $\leps$ for its first positive Neumann eigenvalue,
$B=B(0,1)$ and $S_r=\{x:|x|=r\}$. Unless otherwise indicated, $R=10$.

\subsection{Four fins of constant width}\label{intro:four}
Two perpendicular slabs of thickness $2\eps$ cut out four semicircular
fins with a common diameter. We take
\begin{equation}\label{four}
 \Om=B\cup\{x\in\R^3:|x|<R,\ \min(|x_1|,|x_2|)<\eps\}.
\end{equation}
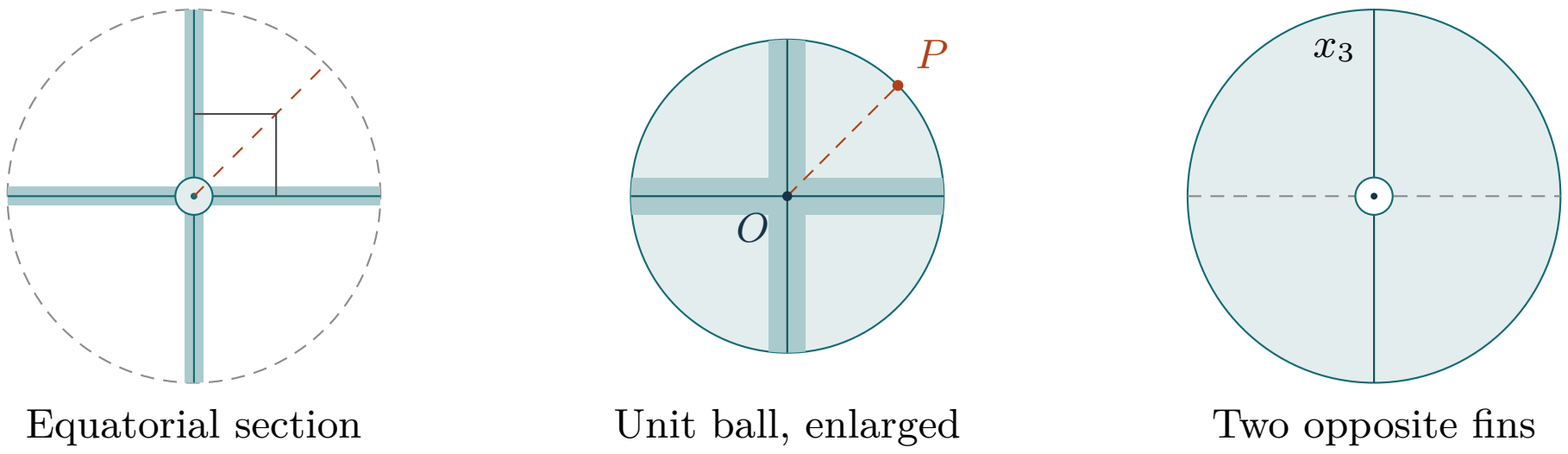
\begin{figure}[htbp]
\centering
\begin{tikzpicture}[x=1cm,y=1cm,font=\footnotesize]
\begin{scope}
\draw[black!45,densely dashed] (0,0) circle(1.43);
\begin{scope}
\clip (0,0) circle(1.43);
\foreach \a in {0,90,180,270}{
\begin{scope}[rotate=\a]
\fill[sea!36] (0,-.070) rectangle (1.47,.070);
\draw[sea] (0,0)--(1.43,0);
\end{scope}}
\end{scope}
\filldraw[fill=sea!12,draw=sea] (0,0) circle(.143);
\fill[sea] (0,0) circle(.026);
\draw[rustfig,dashed] (0,0)--(45:1.43);
\draw[black!70,thin] (.63,0)--(.63,.63)--(0,.63);
\node[below] at (0,-1.50) {Equatorial section};
\end{scope}
\begin{scope}[shift={(4.55,0)}]
\filldraw[fill=sea!12,draw=sea] (0,0) circle(1.2);
\begin{scope}
\clip (0,0) circle(1.2);
\fill[sea!36] (-.14,-1.3) rectangle (.14,1.3);
\fill[sea!36] (-1.3,-.14) rectangle (1.3,.14);
\end{scope}
\draw[sea!80!black] (-1.2,0)--(1.2,0) (0,-1.2)--(0,1.2);
\draw[rustfig,densely dashed] (0,0)--(45:1.2);
\fill[rustfig] (45:1.2) circle(.042) node[above right] {$P$};
\fill[ink] (0,0) circle(.038) node[below left] {$O$};
\node[below] at (0,-1.50) {Unit ball, enlarged};
\end{scope}
\begin{scope}[shift={(9.05,0)}]
\filldraw[fill=sea!12,draw=sea] (0,0) circle(1.43);
\draw[sea!75!black] (0,-1.43)--(0,1.43);
\draw[black!45,densely dashed] (-1.43,0)--(1.43,0);
\filldraw[fill=white,draw=sea] (0,0) circle(.143);
\fill[ink] (0,0) circle(.026);
\node[left] at (0,1.12) {$x_3$};
\node[below] at (0,-1.50) {Two opposite fins};
\end{scope}
\end{tikzpicture}
\caption{Four fins. The widths are exaggerated. The radius from $O=0$
to $P=(1,1,0)/\sqrt2$ bisects a right angle between neighboring fins.
The last panel is the section in the plane $x_2=0$.}\label{fig:fourgeom}
\end{figure}

\begin{theorem}\label{fourthm}
For all sufficiently small $\eps>0$, the domain \eqref{four} is bounded,
Lipschitz and starlike about zero, and satisfies \eqref{nb}. Its first
positive Neumann eigenvalue is simple. A corresponding real eigenfunction
$u$ can be chosen so that
\[
 u(0)>u(x)\quad(x\in\overline{\Om}\setminus\{0\}),\qquad D^2u(0)<0 .
\]
The rotation group has order eight and preserves the third coordinate
axis as an unoriented line. For $1\le r<R$, $S_r\setminus\Om$ has
exactly four connected components.
\end{theorem}

Here and below $D^2u(0)<0$ means that the Hessian is negative
definite. In Theorem~\ref{trivial} the domain is perturbed so as to
have no nontrivial isometries. The maximum remains at the origin,
which is both the centroid and the unique incenter.

\subsection{Three fins of variable width}\label{intro:three}
Place three fins at equal angles around the vertical axis.
Write $k=(0,0,1)$ and $e_j=(\cos(2\pi j/3),\sin(2\pi j/3),0)$
for $j=0,1,2$. The three middle half-planes form the set
\[
 \Sigma=\bigcup_{j=0}^2\{t e_j+z k:t\ge0,\ z\in\R\}.
\]
Each half-plane cuts out a semicircular disk in $B(0,R)$.
For $r=|x|>0$ let $s=\arccos(x_3/r)$ be the polar angle. Put
\begin{equation}\label{w}
 w(s)=\tfrac14+2\sin^4s,\qquad
 W_\eps(x)=w(s)+b\eps(R-r),\qquad b\in\{0,32\}.
\end{equation}
The half-width is $\eps W_\eps(x)$. We take
\begin{equation}\label{three}
 \Om=B\cup\{x:0<|x|<R,\ \dist(x,\Sigma)<\eps W_\eps(x)\}.
\end{equation}

\begin{figure}[htbp]
\centering
\begin{tikzpicture}[x=1cm,y=1cm,font=\footnotesize]
\definecolor{sea}{RGB}{18,107,116}
\definecolor{rustfig}{RGB}{174,65,24}
\begin{scope}[shift={(0,0)}]
\draw[black!40,densely dashed] (0,0) circle (1.72);
\begin{scope}
\clip (0,0) circle (1.72);
\foreach \a in {0,120,240}{
\begin{scope}[rotate=\a]
\fill[sea!38] (0,-.080) rectangle (1.74,.080);
\draw[sea] (0,0)--(1.72,0);
\end{scope}}
\end{scope}
\filldraw[fill=sea!12,draw=sea] (0,0) circle (.172);
\fill[sea] (0,0) circle (.026);
\draw[rustfig,dashed] (0,0)--(-1.72,0);
\fill[rustfig] (-.172,0) circle (.034);
\node[rustfig,above left] at (-.172,0) {$p$};
\draw[<->,thin] (0:.91) arc(0:120:.91);
\node at (60:1.23) {$120^\circ$};
\node[below] at (0,-1.82) {Equatorial section};
\end{scope}
\begin{scope}[shift={(3.95,0)}]
\filldraw[fill=sea!12,draw=sea] (0,1.72) arc(90:-90:1.72) -- cycle;
\draw[black!60] (0,-1.83)--(0,1.84);
\filldraw[fill=white,draw=sea] (0,0) circle(.172);
\draw[sea,thick] (0,0)--(31:1.72);
\draw[black!55,dashed] (0,0)--(1.72,0);
\draw[->] (90:.7) arc (90:31:.7);
\node at (61:.92) {$s$};
\node[left] at (0,1.52) {$k$};
\node[below] at (.83,-1.82) {One middle half-plane};
\end{scope}
\begin{scope}[shift={(7.55,-1.34)},x=3.65cm,y=1.20cm]
\foreach \y/\t in {.25/{1/4},1.25/{5/4},2.25/{9/4}}{
\draw[black!14] (0,\y)--(1,\y);
\node[left] at (0,\y) {$\t$};}
\draw[black!55] (0,2.55)--(0,0)--(1,0);
\draw[rustfig,very thick,samples=91,domain=0:1] plot (\x,{.25+2*(sin(180*\x))^4});
\node[below] at (0,0) {$0$};
\node[below] at (.5,0) {$\pi/2$};
\node[below] at (1,0) {$\pi$};
\node[below] at (.5,-.40) {Leading half-thickness $/\eps$};
\end{scope}
\end{tikzpicture}
\caption{Three fins. The equatorial view exaggerates the width. The point
$p=-e_0$ bisects the gap between two fins on the unit sphere.
The profile on the right gives a leading width at the equator nine
times that at the poles.}\label{fig:threegeom}
\end{figure}
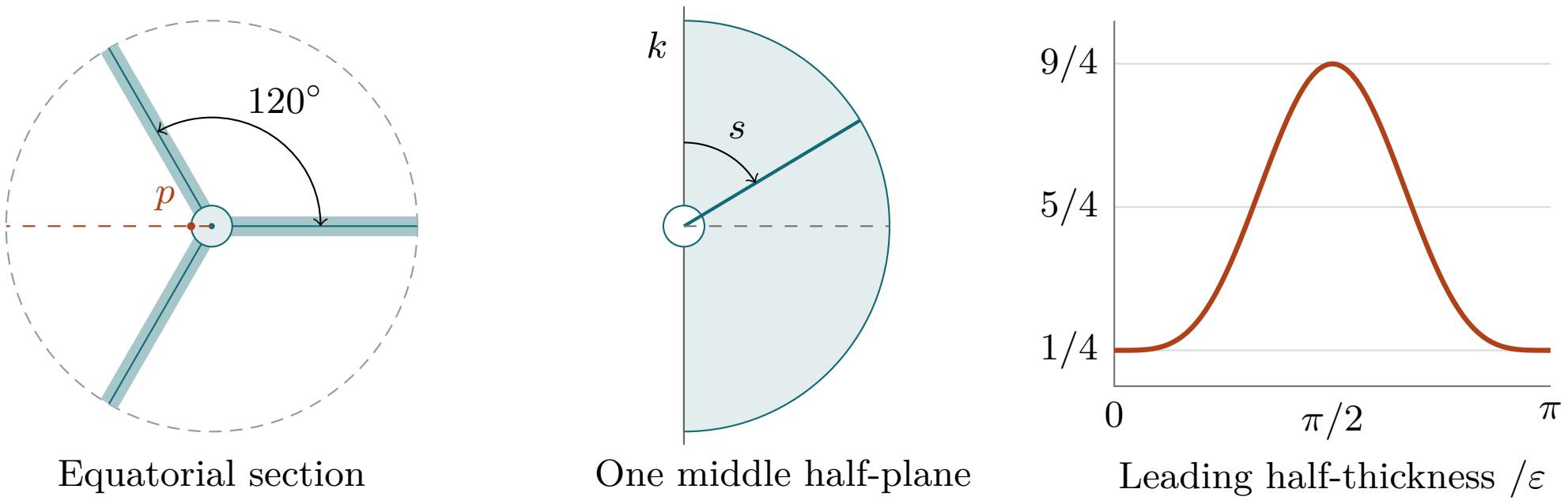

\begin{theorem}\label{threethm}
For either choice of $b$ and all sufficiently small $\eps>0$,
the domain \eqref{three} is bounded, Lipschitz and starlike about zero.
Its first positive Neumann eigenvalue is simple. A corresponding real
eigenfunction $u$ can be chosen so that
\[
 u(0)>u(x)\quad(x\in\overline{\Om}\setminus\{0\}),\qquad D^2u(0)<0.
\]
For $1\le r<R$, $S_r\setminus\Om$ has exactly three connected
components. If $b=32$, then \eqref{nb} holds.
\end{theorem}

The taper with $b=32$ changes the width by only $O(\eps^2)$.
It allows us to prove the distance inequality without changing the
limiting eigenfunction. The leading dependence on $s$, on the other
hand, changes the location of the maximum. If we replace $w$ by $1$
and set $b=0$, the center is still a strict local maximum for $R=10$.
For this constant width the global maximum is attained at the three equatorial points
halfway between consecutive fins (Theorem~\ref{thm:uniform}).

\subsection{Two fins without the central ball}\label{intro:two}
A single slab of constant thickness through $B$ makes the origin a
saddle point (Theorem~\ref{one}). We now vary the thickness and
remove the ball. Write $x=(y,t)\in\R^2\times\R$, $y=(y_1,y_2)$.
For this construction $r=|y|$ is the planar radius and
$s=\arg(y_1+i y_2)$ is the azimuth. Put $D_b=\{y:|y|<b\}$ and $D=D_R$.
For a smooth positive function $w$ on a neighborhood of $\overline D$, let
\begin{equation}\label{slab}
 \Om=\{(y,t): |y|^2+t^2<R^2,\quad |t|<\eps w(y)\}.
\end{equation}
The two halves $y_1>0$ and $y_1<0$ are the fins. Their middle
half-disks have the $y_2$-axis as common diameter.

\begin{figure}[htbp]
\centering
\begin{tikzpicture}[x=1cm,y=1cm,font=\footnotesize]
\definecolor{hot}{RGB}{176,53,22}
\definecolor{cold}{RGB}{27,78,159}
\definecolor{line}{RGB}{39,92,101}
\definecolor{pale}{RGB}{226,240,239}
\foreach \j in {-1,1}{
\begin{scope}[xscale=\j]
\filldraw[draw=line,fill=pale] (0,.82) -- (.49,.82)
 .. controls (.66,.82) and (.60,.235) .. (.79,.23)
 .. controls (2.6,.21) and (3.8,.158) .. (5,.15)
 .. controls (5.16,.15) and (5.1,.053) .. (5.26,.053)
 -- (6,.05) -- (6,-.05) -- (5.26,-.053)
 .. controls (5.1,-.053) and (5.16,-.15) .. (5,-.15)
 .. controls (3.8,-.158) and (2.6,-.21) .. (.79,-.23)
 .. controls (.60,-.235) and (.66,-.82) .. (.49,-.82) --(0,-.82);
\end{scope}}
\draw[black!35,densely dashed] (-5.98,0)--(5.98,0);
\draw[black!75,densely dashed] (0,-.82)--(0,.82);
\fill[cold] (-4.38,0) circle(.07);
\fill[hot] (4.38,0) circle(.07);
\draw[cold] (-4.38,.13)--(-4.38,.52) node[above]{Minimum};
\draw[hot] (4.38,.13)--(4.38,.52) node[above]{Maximum};
\node[below] at (0,-.86) {Nodal plane $y_1=0$};
\end{tikzpicture}
\caption{The section $y_2=0$ of the slab. The thickness and the distances
of the extrema from the outer transition are exaggerated. In the
construction below the whole domain lies in $|t|<10\eps$.}\label{fig:twogeom}
\end{figure}
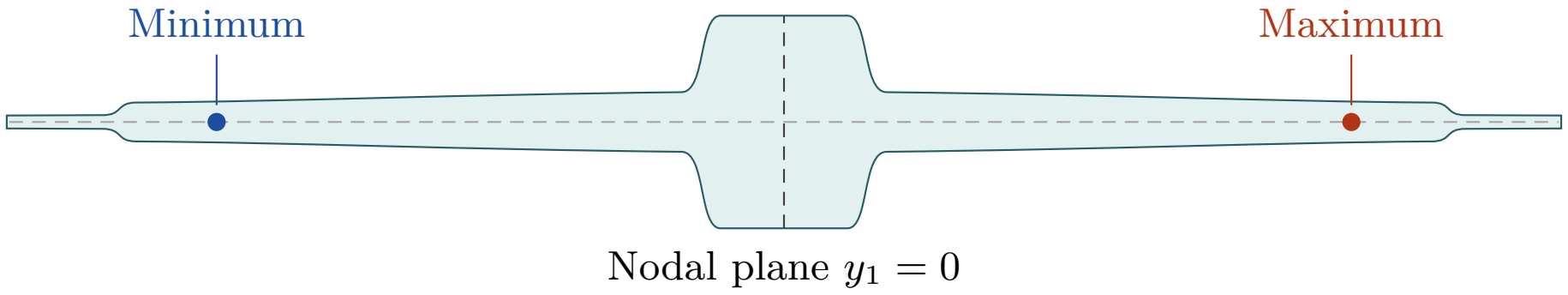

\begin{theorem}\label{twothm}
There is a fixed smooth positive profile $w$, even in $y_1$ and $y_2$
and nonincreasing on every ray, such that for all sufficiently small
$\eps>0$ the domain \eqref{slab} is Lipschitz, starlike about zero
and satisfies \eqref{nb}. For every $r>0$ the set $S_r\setminus\Om$
has at most two connected components.

The first positive Neumann eigenvalue is simple. A corresponding real
eigenfunction $v_\eps$ has a unique maximum at $(q_\eps,0,0)$ and a
unique minimum at $(-q_\eps,0,0)$, where $1<q_\eps<R$.
Both extrema are nondegenerate and the nodal set in $\Om$ is
$\Om\cap\{y_1=0\}$. In particular,
\[
 \min_{\overline\Om}v_\eps<\min_{\partial\Om}v_\eps<0
    <\max_{\partial\Om}v_\eps<\max_{\overline\Om}v_\eps .
\]
\end{theorem}

The profile $w$ can be chosen so that adding $B$ to \eqref{slab} gives two interior
maxima of the same sign, one in each fin
(Proposition~\ref{prop:common}).

\subsection{Outline of the proofs}

In \eqref{four} and \eqref{three} let $N=4$ and $N=3$, respectively.
Normalize a first nonconstant eigenfunction $u_\eps$ by
$\int_{\Om}u_\eps^2=2N\pi\eps$. To first order the area of
$S_r\cap\Om$, $1<r<R$, is $2N\pi\eps r$. For $F\in H^1(1,R)$, $F\ne0$, extend $F(|x|)$ by zero on $B$.
If $F(1)=0$, the Rayleigh quotient of this extension, after
subtraction of its mean, tends to
\[
 \frac{\int_1^R r |F'(r)|^2\,dr}{\int_1^R r F(r)^2\,dr},
 \qquad F(1)=0 .
\]
Its minimum $\lambda$ is smaller than the first positive Neumann
eigenvalue $\lambda_B$ of $B$. Along any sequence on which
$(2N\pi\eps)^{-1}\int_B u_\eps^2\to m$ we obtain
\[
 \lambda\ge\limsup\leps\ge\liminf\leps\ge m\lambda_B+(1-m)\lambda .
\]
Thus $m=0$. The Dirichlet condition at $1$ in the lower bound
follows from the trace estimate \eqref{trace}. In Section~\ref{sec:limits} we show that,
with an appropriate choice of sign, the eigenfunction on the fins
converges in mean square to $-F$, where $F$ is the positive minimizer
normalized as in \eqref{dn}.

To locate the maximum one needs the first nonzero term in $B$.
Put $c=F'(1)$. On compact subsets of the closed ball away from the
limiting openings $\Gamma$ we have
\[
 \frac{u_\eps}{2N\pi\eps c}\longrightarrow U,\qquad
 -\Delta U=\lambda U\ \hbox{in }B,\qquad
 \partial_\nu U=-\mu\ \hbox{on }\partial B .
\]
Here $\mu$ is a probability measure on $\Gamma$, given by
\eqref{mu}, and the boundary condition is understood in the sense of
\eqref{dual}. In particular, redistributing the width of a fin while
keeping its mean fixed changes $\mu$ but leaves $F$ unchanged.
The estimates in Sections~\ref{sec:pot} and~\ref{sec:transfer} give
$U(0)-U(x)\ge c'|x|^2$ for the two choices in
Theorems~\ref{fourthm} and~\ref{threethm}. Also $U(x)\to-\infty$ as
$x\to\Gamma$. A surface on which $u_\eps<0$ then separates the
origin from all the openings. Since $\{u_\eps>0\}$ is connected,
no estimate on the maximum in the fins is needed.

For \eqref{slab} the limit is instead the Neumann problem
\eqref{disk} on the disk with weight $w$. We choose the thickness
near the center so that the eigenfunction is odd in $y_1$, and
near the circumference so that the maximum and minimum move into
the disk (Sections~\ref{sec:two}--\ref{sec:collar}). Even uniform
convergence to this eigenfunction does not distinguish a maximum
in the middle plane from one on a face of the slab. At the planar
maximum the term of order $\eps^2$ in the variation across the
slab vanishes. The term of order $\eps^4$, computed in
Lemma~\ref{disk:local}, gives the strict inequality.

\section{Numerical illustrations}\label{sec:picture}
\begin{figure}[!ht]
\centering
\includegraphics[width=.96\linewidth,trim=34bp 34bp 34bp 70bp,clip]{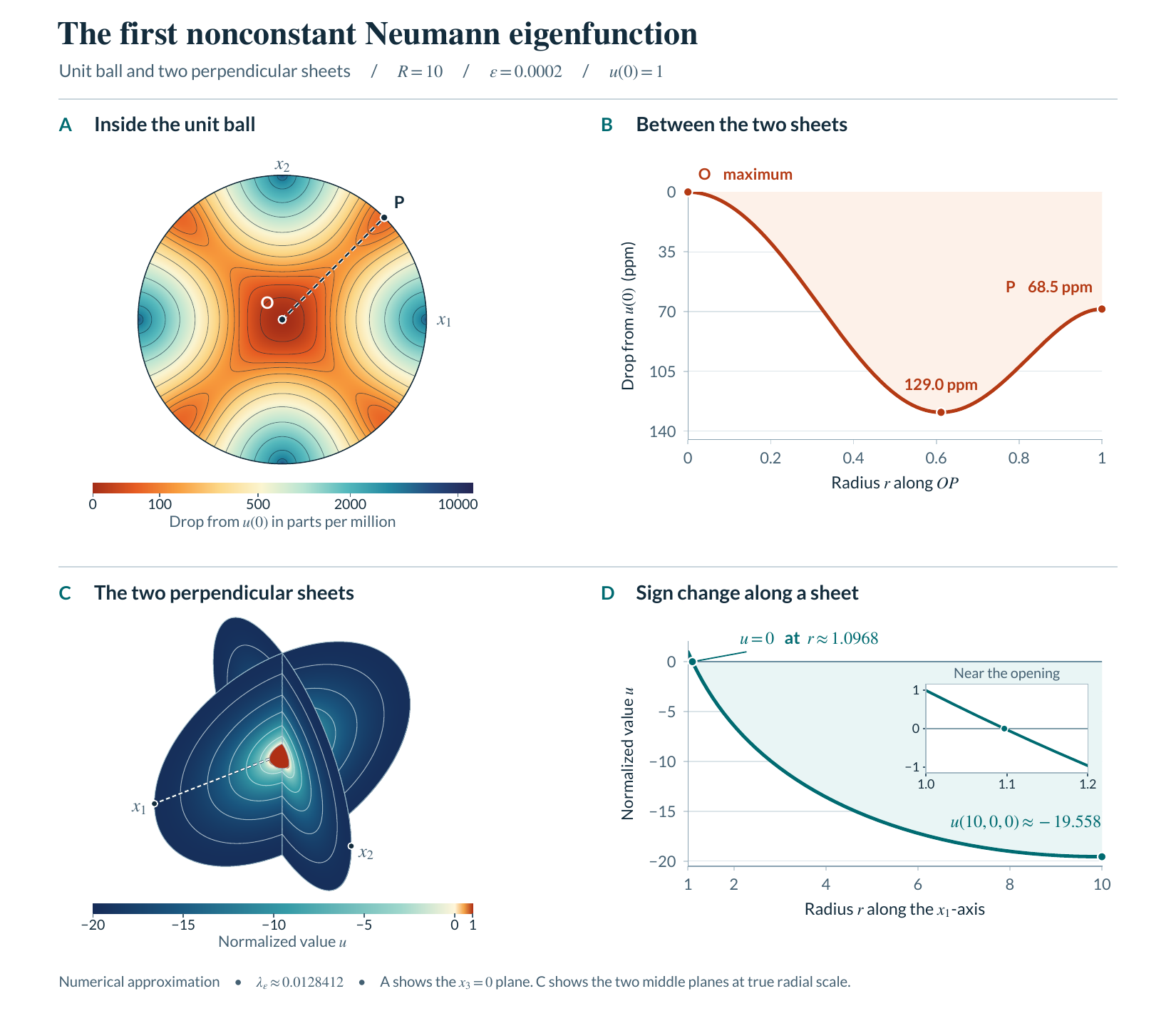}
\caption{\small Four fins. The upper panels show $10^6(1-u)$ in the plane
$x_3=0$ (A, nonlinear color scale) and along $OP$, $P=(1,1,0)/\sqrt2$ (B).
The lower panels show $u$ on the middle planes of the fins (C) and
on the positive $x_1$-axis from $1$ to $10$ (D).}\label{fig:four}
\end{figure}

\begin{figure}[!ht]
\centering
\includegraphics[width=.96\linewidth,trim=34bp 34bp 34bp 70bp,clip]{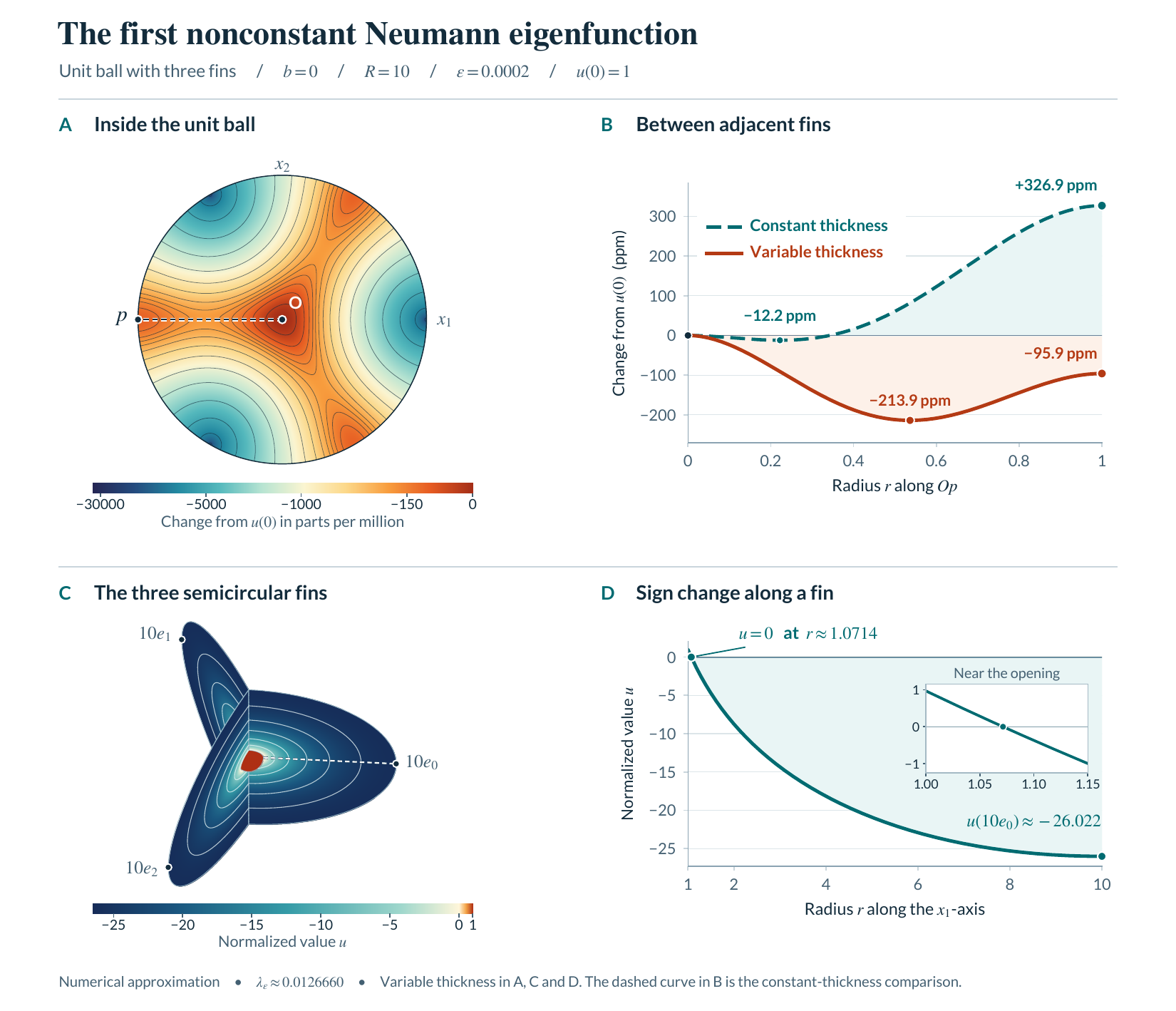}
\caption{\small Three fins. Panels A and B show $10^6(u-1)$ in the equatorial
disk and along $Op$, $p=-e_0$. The sign is reversed relative to
Fig.~\ref{fig:four}. The dashed curve in B is for constant thickness.
Panels C and D show $u$ on the unit sphere and the middle planes of
the fins, and along $[e_0,10e_0]$, respectively.}\label{fig:three}
\end{figure}

In Figs.~\ref{fig:four} and~\ref{fig:three}, $R=10$, $\eps=0.0002$
and $u(0)=1$. The upper panels show the variation of $u$ in the
unit ball in parts per million.

\noindent
{\it Four fins.} The computed eigenvalue is $\leps\approx0.0128412$.
Along $OP$, $u(rP)$ decreases to $0.9998710$ at $r\approx0.6115$,
then increases to $u(P)\approx0.9999315$. Thus $u(0)-u(P)$ is only
$68.5$ parts per million. Along the positive $x_1$-axis, $u$ decreases
from $u(1,0,0)\approx0.988$ to $u(10,0,0)\approx-19.558$,
crossing zero at $r\approx1.0968$.

\smallskip
\noindent
{\it Three fins.} For $b=0$ and $w$ as in \eqref{w}, we obtain
$\leps\approx0.0126660$. The two curves in Fig.~\ref{fig:three}B
initially fall and then rise. For the profile \eqref{w}, $u(rp)$
reaches its minimum at $r\approx0.5364$ and rises to $u(p)\approx0.9999041$.
For constant thickness it recovers the central value at $r\approx0.3428$
and rises to $u(p)\approx1.0003269$.

In Fig.~\ref{fig:three}D the sign changes at $r\approx1.0714$.
In both examples the computed positive nodal domain extends beyond
$B$. For sufficiently small $\eps$ it lies in $B$; see
Remark~\ref{rem:thickness}.

The computations used fourth degree finite elements on
$x_1\ge x_2\ge0$, $x_3\ge0$ for four fins and on one twelfth of
the domain for three fins. In $B$ only the angles were discretized;
the radial equations were solved by series. In the fins all three
variables were discretized, matching values and normal fluxes at
the openings. The last refinement changed the values at $P$ and $p$
by less than $10^{-9}$. There are no certified error bounds.

\begin{figure}[!ht]
\centering
\includegraphics[width=\linewidth]{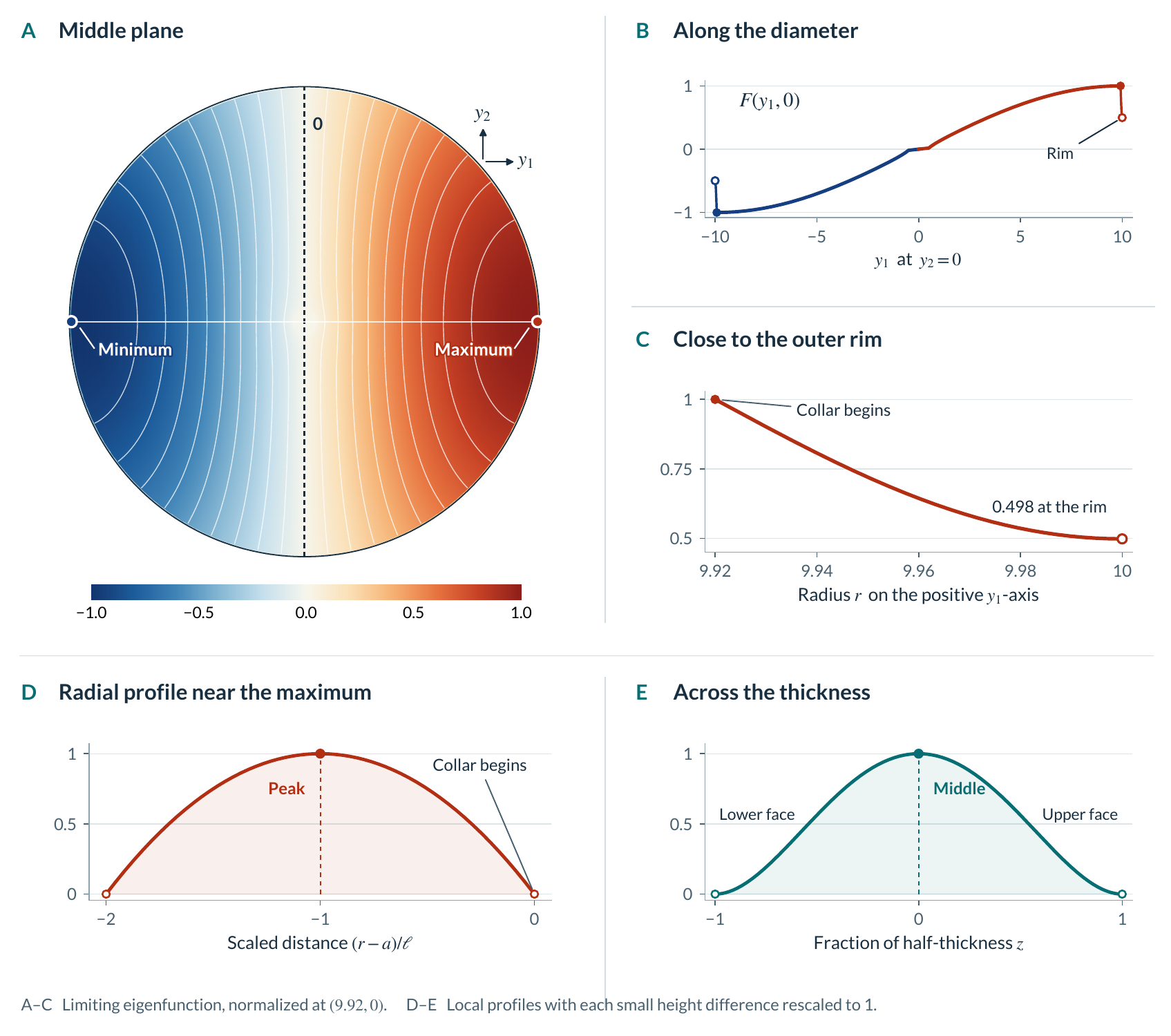}
\caption{\small Two fins. A: the limiting eigenfunction in the middle plane.
The dashed line is the nodal diameter. B: values along the $y_1$-axis.
The solid dots mark the extrema and the open dots the ends of the diameter.
C: the last $0.08$ units of the positive radius. D: displacement of the
maximum from $r=9.92$. E: maximum at each relative height
$z=t/(\eps w(y))$. In D and E the vertical scales are chosen so that
the maximum is one.}\label{fig:two}
\end{figure}

\newpage
\noindent
{\it Two fins.} In the example of Fig.~\ref{fig:two} the thickness
of the slab decreases sharply at $r=9.92$. In the limit shown in
panels A--C the maximum is one, attained at $(9.92,0)$ in the disk.
Panel D shows, on a much finer scale, the inward displacement of the
maximum before passage to the limit.

The value $0.498$ in panel C is the limiting value at the outer rim.
The largest boundary value is attained on a face of the slab, much
closer to the maximum. The difference between the two values in
panel E at $z=0$ and $z=1$, before rescaling, is of order $\eps^4$.
The parameters and the rescalings in panels D and E are given in
Appendix~\ref{app:plots}.

\clearpage
\section{Geometry of the domains with a central ball}\label{sec:geom}
Denote the Cartesian unit vectors by $\mathbf a_1,\mathbf a_2,\mathbf a_3$.

\subsection{Four fins}\label{sec:fourgeom}
The domain in \eqref{four} is starlike about zero, being the union
of three convex sets containing zero.
For \eqref{nb}, take $x\in\Om$, $0\le t\le1$ and $y\in\Om^c$. Change the coordinate signs of
$y$ to agree with those of $x$, obtaining $y'$ with
$|y'-tx|\le |y-tx|$. If $z\in\Om^c$ and
$|\widetilde z_i|\ge |z_i|$, $i=1,2,3$, then $\widetilde z\in\Om^c$.
Thus $y'+(1-t)x\in\Om^c$ and
\[
 \dist(x,\Om^c)\le |y'+(1-t)x-x|\le |y-tx|.
\]
Taking the infimum over $y$ gives \eqref{nb}. For $1\le r<R$, the four
components of the complement on the sphere are the nonempty,
geodesically convex sets given by the four sign choices in
$\pm x_1\ge\eps$, $\pm x_2\ge\eps$.

To verify the Lipschitz property, suppose $\eps<1/\sqrt2$.
At a boundary point consider those among the planes
$x_i=\pm\eps$, $i=1,2$, and the spheres $S_1,S_R$ which pass
through the point. Their normals are linearly independent. Indeed,
if the radius vector belonged to the span of the plane normals, its
length would be at most $\sqrt2\eps$. Choose a direction in which
all the corresponding defining functions $\eps\mp x_i$, $1-|x|$,
$R-|x|$ have positive derivative. In this direction the boundary
is locally the graph of a minimum or maximum, or a composition of
the two, of finitely many smooth functions. In particular it is
Lipschitz.

Every isometry of $\Om$ fixes its centroid $0$. An orthogonal
symmetry permutes the planes containing relatively open subsets of
the boundary. Their unit normals are $\{\pm \mathbf a_1,\pm \mathbf a_2\}$,
so the symmetries are precisely
signed permutations of the first two coordinates together with
either sign of the third. Exactly eight
preserve orientation.

\subsection{Three fins}\label{sec:threegeom}
Consider \eqref{three} with the profile \eqref{w}.
We also allow $w\equiv1$ and $b=0$ for the comparison in
Section~\ref{sec:uniform}. The homogeneity of $\dist(\cdot,\Sigma)$ and the
monotonicity of $W_\eps$ along rays imply that $\Om$ is starlike
about zero. In each of the three sectors between
consecutive half-planes, let $L_1,L_2$ be the signed distances to
their supporting planes, positive in the sector. The nearest of the
two rays in a horizontal section makes an angle at most $\pi/3$ with
the horizontal position vector. If this angle is $\alpha$, projection onto the nearer ray lies
on the ray, and $\sin\alpha\le\sin(2\pi/3-\alpha)$. Thus
$\dist(x,\Sigma)=|(x_1,x_2)|\sin\alpha=\min(L_1,L_2)$ there. The complement is the union of
$\{|x|\ge R\}$ and the three sets
\begin{equation}\label{cells}
 C=\{1\le|x|\le R,\ L_i(x)\ge\eps W_\eps(x),\ i=1,2\}.
\end{equation}
On $S_r$ for $1\le r<R$ these sets are disjoint. Within a sector at
fixed height, movement towards its azimuthal bisector increases the
smaller distance. On the bisector the inequalities reduce to
\[
 r(\sqrt3/2)v\ge\eps W_\eps,\qquad v=\sin s.
\]
The left side minus the right side is strictly increasing in $v$ for
small $\eps$ and is positive at $v=1$. Thus the admissible polar angles on the bisector
form an interval containing $\pi/2$. This proves that each piece
is connected and nonempty. For $r<1$ the complement on the sphere is empty, and
for $r\ge R$ it is the whole sphere.

The same graph argument as in Section~\ref{sec:fourgeom} gives
the Lipschitz property. In fact at $L_i=\eps W_\eps$,
$\nabla L_i\cdot x/|x|=O(\eps)$, and if both equalities hold,
$|(x_1,x_2)|=O(\eps)$. The two horizontal normals are linearly
independent and $|\nabla W_\eps|$ is bounded on $1\le|x|\le R$.
Hence the gradients of those among $L_i-\eps W_\eps$, $1-|x|$ and
$R-|x|$ which vanish at the point are linearly independent.

\smallskip\noindent
To prove \eqref{nb}, take $b=32$. Let $x=r\xi\in\Om$, $|\xi|=1$, $r>0$, and let $y$
be a closest point in the complement. If $|y|=R$, then $y=R\xi$.
Otherwise $y$ lies in one of the sets \eqref{cells} and
$L_i(\xi)\ge0$ for its two sides. Indeed reflection in either plane
preserves the complement and would bring $y$ closer if $L_i(\xi)<0$.

Write $\nu=y/|y|$. We claim that $|\xi-\nu|\le8\eps$. Put $a=\max(1,r)$ and let
$e$ be the horizontal unit bisector of this sector. Put
$z=a(a\xi+4\eps e)/|a\xi+4\eps e|$. Then $|z-a\xi|\le8\eps$ and
\[
 L_i(z)\ge \frac{a}{a+4\eps}\,2\sqrt3\,\eps
 >\eps W_\eps(z)
\]
for small $\eps$. Here $W_\eps\le9/4+288\eps$.
Consequently
\[
 (|y|-r)^2+r|y|\,|\xi-\nu|^2
 \le |z-x|^2=(a-r)^2+(r/a)|z-a\xi|^2,
\]
which proves the claim since $\big||y|-r\big|\ge a-r$ and $|y|\ge1$.
Now $|\xi-(\xi\cdot\nu)\nu|\le8\eps$, $\xi\cdot\nu\ge1-32\eps^2$
and $|w'|\le3$. Hence
\[
 \nabla W_\eps(y)\cdot\xi
 \le 24\eps-32\eps(1-32\eps^2)<0.
\]
It follows that $y+h\xi\in C$ for all small $h>0$. Indeed, $|y+h\xi|$ increases, $L_i(\xi)\ge0$ and $W_\eps$
decreases. Thus $|y+h\xi-x|^2\ge |y-x|^2$ and $(y-x)\cdot\xi\ge0$.
This inequality also holds if $y=R\xi$. Consequently the Lipschitz function
$g(t)=\dist(t\xi,\Om^c)$ satisfies
\[
 g'(r)=\frac{(x-y)\cdot\xi}{|x-y|}\le0
\]
at every point of differentiability with $r\xi\in\Om$, since
$g(t)\le |t\xi-y|$ with equality at $r$. This proves \eqref{nb}.

\section{A common limit for the two constructions}\label{sec:limits}
We use different normalizations in $B$ and in $\Om\setminus\overline B$.
With the normalization for which the first nonconstant eigenfunction
has a nonzero limit on the fins, it tends to zero in $B$. The limit
on the fins is the same for both domains. In $B$ we divide the
eigenfunction by a further factor of order $\eps$. The resulting
limit depends on how the normal derivative is distributed on the
openings.

\subsection{Coordinates and the measure on the openings}
Let $N=4$ or $3$, and use the notation
\[
 e_j=(\cos(2\pi j/N),\sin(2\pi j/N),0),\qquad
 Y_j(s)=\sin s\,e_j+\cos s\,k,\quad j=0,\ldots,N-1 .
\]
Take $\Sigma$ to be the union of the $N$ middle half-planes
spanned by $e_j$ and $k=\mathbf a_3$, with nonnegative coefficient of $e_j$.
For $N=4$ take $w=W_\eps=1$. In this case $\Sigma$ is the union of
the two coordinate planes of \eqref{four} and
$\dist(x,\Sigma)=\min(|x_1|,|x_2|)$. For $N=3$ take $w,W_\eps$ as
in \eqref{w}, or $w=W_\eps=1$ as in Section~\ref{sec:uniform}.
With this notation \eqref{three} describes all three cases.

Write $\Gamma=\Sigma\cap\sph$, $D_\eps=\Om\setminus\overline B$ and
$a=2N\pi\eps$. Since $\int_0^\pi w(s)\,ds=\pi$ for both choices of $w$,
we obtain a probability measure $\mu$ on $\Gamma$ by setting
\begin{equation}\label{mu}
 \int_\Gamma g\dmu=\frac1{N\pi}\sum_{j=0}^{N-1}
       \int_0^\pi g(Y_j(s))w(s)\,ds .
\end{equation}
For the four fins this is normalized arclength on two great circles.

Partition $D_\eps$ into $2N$ pieces by the fin half-planes and the
sector bisectors, ignoring null sets. Fix a fin direction $e=e_j$ and
one of its two horizontal unit normals $n$. In the piece between that
fin and the adjacent bisector on the $n$ side, set $h=X\cdot n$ and
$\kappa=\cot(\pi/N)$. Thus $\kappa=1$ for four fins and
$\kappa=1/\sqrt3$ for three. Write
\[
 p_h=\sqrt{r^2-h^2},\quad
 \beta=\arcsin(\kappa h/p_h),\quad
 \theta=\beta+(1-2\beta/\pi)s,\quad
 X=p_h(\sin\theta\,e+\cos\theta\,k)+hn .
\]
Here $X\cdot e>\kappa h$ gives precisely the part of the sector
in question and $\dist(X,\Sigma)=h$. For
$(r,s,z)\in Q=(1,R)\times(0,\pi)\times(0,1)$, define $h$ by
\[
 h=\eps zW_\eps(X).
\]
The right hand side maps $[0,3\eps]$ into itself and its derivative
in $h$ is $O(\eps)$ uniformly. This follows directly from
$\sin^4(\arccos(X_3/r))=(1-X_3^2/r^2)^2$ and the formulas above.
Thus $h$ is uniquely determined and smooth, and
$h_z=\eps(w(s)+O(\eps))$, $h_r,h_s=O(\eps)$. Denote the resulting
map by $X_{en}$. The Jacobian in $(r,\theta,h)$ is $r$, hence
\begin{equation}\label{coord}
 J=r(1-2\beta/\pi)h_z,\qquad
 X_r=X/r+O(\eps),\quad X_s\perp X,\quad |X_s|\le C,\quad
 |X_z|\le C\eps .
\end{equation}
Since $|X|=r$, we have $X_r\cdot(X/r)=1$ and
$X_s,X_z\perp X$. Hence $J$ is also the surface Jacobian at fixed $r$.
In particular, $J/\eps\to rw(s)$ uniformly and stays bounded away
from zero. For continuous $g$ on the closed annulus,
\begin{equation}\label{measure}
 \frac1a\int_{D_\eps}g(x)\,dx\ \longrightarrow \int_1^R r\int_\Gamma g(r\omega)\dmu(\omega)\,dr.
\end{equation}
In particular, writing $T_\eps=\Om\cap\sph$ for the opening,
\[
 |D_\eps|=O(a),\qquad |T_\eps|=a(1+O(\eps)),\qquad
 \sup_{x\in D_\eps\cup T_\eps}\dist(x/|x|,\Gamma)=O(\eps).
\]

At $z=0$ the boxes on opposite sides of a fin agree. At $s=0$ or
$\pi$ the boxes from neighboring fins meet on their bisector with
the same $(r,z)$, since both give the same distance $h$ and polar
angle there. These face identifications connect all $2N$ boxes.
The traces of any $H^1(D_\eps)$ function agree on paired faces.

\subsection{The radial equation}
Let $\lambda$ and $F$ be the lowest eigenvalue and positive normalized
eigenfunction of
\begin{equation}\label{dn}
 -(rF')'=\lambda rF,\qquad F(1)=F'(R)=0,\qquad
 \int_1^R rF^2\,dr=1 .
\end{equation}
For $R=10$ the function $g(r)=\log r$ gives, with $L=\log 10$,
\begin{equation}\label{lambda}
 0<\lambda\le
 \frac{L}{50(L^2-L+1/2)-1/4}<\frac1{75}<\lambda_B ,
\end{equation}
where $\lambda_B$ denotes the first positive Neumann eigenvalue of
$B$. Indeed, for smooth $v$ with mean zero on $B$,
\begin{align*}
 2|B|\int_B v^2\,dx&=\int_{B\times B}|v(x)-v(y)|^2\,dx\,dy\\
 &\le4\int_0^1\!\int_{B\times B}|\nabla v((1-t)x+ty)|^2\,dx\,dy\,dt\\
 &\le32|B|\int_B|\nabla v|^2\,dx .
\end{align*}
In the last inequality change variables in $x$ for $t\le1/2$
and in $y$ otherwise. Thus $\lambda_B\ge1/16$. In the rest of
this section $R>1$ may be arbitrary provided $\lambda<\lambda_B$.

Let $\leps$ be the first positive Neumann eigenvalue of $\Om$ and
let $\ue$ be any corresponding real eigenfunction with
$\int_{\Om}\ue^2\,dx=a$. Write $\nabla_T$ for the component of
the Euclidean gradient tangent to the sphere through the point.

\begin{lemma}\label{shell}
As $\eps\downarrow0$, $\leps\to\lambda$. For all sufficiently small
$\eps$ the eigenvalue is simple. After a choice of sign,
\begin{equation}\label{shelllim}
 \int_{D_\eps}|\ue+F(|x|)|^2\,dx=o(a),\qquad
 \int_{D_\eps}|\nabla_T\ue|^2\,dx=o(a),\qquad
 \int_B\ue^2\,dx=o(a).
\end{equation}
\end{lemma}

\begin{proof}
Set $v=F(|x|)$ on $D_\eps$ and $v=0$ on $B$. Then
$v\in H^1(\Om)$ since $F(1)=0$.
By \eqref{measure}, its energy is $a(\lambda+o(1))$ and its squared
norm is $a(1+o(1))$. Subtracting the global mean reduces the latter
by $O(a^2)$. Hence $\limsup\leps\le\lambda$ and
$\|\ue\|_{H^1(B)}^2=O(a)$. The trace inequality on $B$ gives
\begin{equation}\label{trace}
 \int_{T_\eps}|\ue|^2\dS
 \le |T_\eps|^{1/2}\|\ue\|_{L^4(\sph)}^2=O(a^{3/2}),
\end{equation}
where $\sigma$ is surface area on $\sph$.

For each $(e,n)$ set $v_{en}^\eps=\ue\circ X_{en}$. These functions are
bounded in $H^1(Q)$ by \eqref{coord} and the normalization, and
$\|\partial_z v_{en}^\eps\|_2=O(\eps)$. Along a subsequence they
converge weakly in $H^1$ and strongly in $L^2$ to functions
$v_{en}(r,s)$. All trace identifications persist by weak continuity
of the trace operator. At $r=1$ the traces tend to zero in $L^2$ by
\eqref{trace} and the surface Jacobian in \eqref{coord}.

Pass to a further subsequence such that $a^{-1}\int_B\ue^2\to m$.
Since $\int_B\ue=-\int_{D_\eps}\ue=O(a)$, the Poincar\'e inequality on $B$ gives
\[
 \liminf_{\eps\downarrow0}\frac1a\int_B|\nabla\ue|^2\,dx\ge\lambda_B m
\]
along this subsequence. For the exterior, \eqref{coord} yields
\[
 \|\partial_r v_{en}^\eps-(\partial_r\ue)\circ X_{en}\|_{L^2(Q)}
 \le C\eps\,\|(\nabla\ue)\circ X_{en}\|_{L^2(Q)}=O(\eps),
\]
where $\partial_r\ue(x)=(x/|x|)\cdot\nabla\ue(x)$. Thus
\begin{align*}
 1-m&=\frac1{2N\pi}\sum_{e,n}\int_Q rw(s) |v_{en}|^2\,dr\,ds\,dz,\\
 \liminf\frac1a\int_{D_\eps}|\partial_r\ue|^2\,dx
 &\ge \frac1{2N\pi}\sum_{e,n}\int_Q rw(s) |\partial_r v_{en}|^2\,dr\,ds\,dz
 \ge\lambda(1-m).
\end{align*}
The last inequality is \eqref{dn} on each interval in $r$.
Consequently
\[
 \lambda\ge\limsup\leps\ge\liminf\leps
 \ge\lambda+(\lambda_B-\lambda)m .
\]
Hence $m=0$, $\leps\to\lambda$ and equality holds in the radial
variational bound. Also
\[
 \frac1a\int_{D_\eps}|\nabla_T\ue|^2\,dx
 \le \leps-\frac1a\int_{D_\eps}|\partial_r\ue|^2\,dx\to0.
\]

By $X_s\perp X$ we now have $\|\partial_s v_{en}^\eps\|_2=o(1)$.
Thus $v_{en}=c_{en}F(r)$ for constants $c_{en}$. The matching
traces make all constants equal, and the normalization makes their
common absolute value one. Choose the sign by requiring
$\int_{D_\eps}\ue F(|x|)\,dx\le0$. Every subsequence then has a
further subsequence with limit $-F$ on each box, proving
\eqref{shelllim}. Two orthogonal eigenfunctions would have inner
product $a+o(a)$ with these normalizations, which proves simplicity.
\end{proof}

\subsection{The limiting eigenfunction in the ball}\label{sec:ball}

Integrating \eqref{dn} and using $F'(R)=0$ gives
\[
 c:=F'(1)=\lambda\int_1^R rF(r)\,dr>0,\qquad U_\eps:=\frac{\ue}{ac}.
\]
Let $G_\tau=(-\Delta_{N,B}-\tau)^{-1}$ denote the Neumann resolvent
of $B$. Since $0<\lambda<\lambda_B$, $G_\lambda$ maps $L^2(B)$ boundedly into
$H^2(B)\subset C(\overline B)$. Define $U\in L^2(B)$ by
\begin{equation}\label{dual}
 \int_B U f\,dx=-\int_\Gamma (G_\lambda f)(y)\dmu(y),
 \qquad f\in L^2(B).
\end{equation}
Thus $U$ solves $-\Delta U=\lambda U$ in $B$ with outward normal
derivative $-\mu$ in the following sense: for $v\in H^2(B)$ with
$\partial_\nu v=0$,
\[
 \int_B U(-\Delta v-\lambda v)\,dx=-\int_\Gamma v\,d\mu .
\]

\begin{lemma}\label{compact}
$U_\eps\to U$ in $C^2$ on every compact subset of
$\overline B\setminus\Gamma$, with derivatives taken from inside $B$.
\end{lemma}

\begin{proof}
Fix $d>0$ and let $\|f\|_{L^2(B)}\le1$ with $f=0$ at distance less
than $d$ from $\Gamma$. Set $v=G_{\leps}f$ and extend $v$ to $D_\eps$
by $v(r,\omega)=v(1,\omega)$. The traces agree on the opening, so
this is an admissible $H^1$ test function. The weak eigenvalue equation
and the Neumann condition for $v$ on $\partial B$ give
\begin{equation}\label{test}
 \int_B\ue f\,dx
  =\leps\int_{D_\eps}\ue v\,dx
       -\int_{D_\eps}\nabla_T\ue\cdot\nabla_T v\,dx .
\end{equation}
The $L^2(B)\to H^2(B)$ norms of $G_{\leps}$ are bounded uniformly
for $\leps$ near $\lambda$. In the $d/2$ neighborhood of $\Gamma$, the equation for
$v$ is homogeneous. Local elliptic estimates up to the smooth Neumann
boundary give a $C^1$ bound there depending only on $d$. Thus the last
term is $o(a)$ by \eqref{shelllim}. Replacing $\ue$ by $-F$ in the
first term also costs $o(a)$, uniformly in $f$. The resolvent identity
gives $\|G_{\leps}-G_\lambda\|_{L^2\to H^2}\to0$. The convergence in
\eqref{measure} is uniform for $g(r\omega)=F(r)(G_\lambda f)(\omega)$
with $\|f\|_2\le1$, by compactness of $H^2(B)\hookrightarrow
C(\overline B)$ and the bounded total mass in \eqref{measure}.
Thus \eqref{test} gives, uniformly in $f$ as above,
\[
 \int_B U_\eps f\,dx=
 -\frac{\lambda}{c}\int_1^R rF(r)\,dr
    \int_\Gamma G_\lambda f\,d\mu+o(1)
 =\int_B U f\,dx+o(1).
\]
Taking the supremum over these $f$ proves $L^2$ convergence on
$\{x\in B:\dist(x,\Gamma)\ge d\}$.

On every smaller region away from $\Gamma$, $U_\eps$ satisfies
$-\Delta U_\eps=\leps U_\eps$ and has homogeneous Neumann condition
on the spherical boundary there for small $\eps$. Local interior and
boundary estimates of successively higher order, followed by compact
embedding, give the asserted convergence.
\end{proof}

\section{Two estimates for the potential on the sphere}\label{sec:pot}
The following estimates concern the part of the expansion of
$4\pi(U(0)-U(r\omega))$ in Section~\ref{sec:transfer} which is
independent of $\lambda$. For $\omega\in\sph$ and $0\le r<1$ put
\begin{equation}\label{pot}
 A(r,\omega)=\int_\Gamma\frac{\dmu(y)}{|r\omega-y|},\qquad
 H(r,\omega)=2(A(r,\omega)-1)+
       \int_0^r\frac{A(s,\omega)-1}{s}\,ds .
\end{equation}

\subsection{Four fins and two great circles}
Here $\Gamma=\{\omega\in\sph:\omega_1\omega_2=0\}$ and $\mu$ is
normalized arclength on $\Gamma$.

\begin{lemma}\label{newton4}
Uniformly in $\omega$ and $0\le r<1$,
\[
 \frac{r^2}{2}+H(r,\omega)\ \ge\ \frac9{1280}r^2.
\]
Moreover $H(r,\omega)\to+\infty$ uniformly as
$\dist(r\omega,\Gamma)\to0$.
\end{lemma}

\begin{proof}
Write $x=r^2$ and $b_i=1-\omega_i^2$, $i=1,2$. On the circle normal
to $\mathbf a_i$, the scalar product $\omega\cdot y$ has the distribution
of $\sqrt{b_i}\cos\theta$ with $\theta$ uniform on $[0,2\pi]$.
Use the binomial series for $(1-2r\omega\cdot y+r^2)^{-1/2}$
after factoring out $(1+x)^{-1/2}$. The odd terms integrate to
zero and the mean of $\cos^{2k}\theta$ is $\binom{2k}{k}/4^k$.
Hence
\[
 A=\frac1{\sqrt{1+x}}
 \sum_{k=0}^\infty c_k\left(\frac{4x}{(1+x)^2}\right)^k
 \frac{b_1^k+b_2^k}{2},\qquad
 c_k=\frac{\binom{4k}{2k}\binom{2k}k}{4^{3k}}.
\]
The series is absolutely convergent for $r<1$.
Since $(b_1+b_2)/2\ge1/2$, convexity gives
$(b_1^k+b_2^k)/2\ge2^{-k}$ for $k\ge1$. Truncating at $k=4$ gives
\[
 A\ge\frac{P(x)}{(1+x)^{17/2}},\qquad
 P(x)=\sum_{k=0}^4 c_k(2x)^k(1+x)^{8-2k}.
\]
We claim that on $[0,1]$,
\begin{equation}\label{minor}
 \frac{P(x)}{(1+x)^{17/2}}\ge
 \max\{Q_1(x),Q_2(x)\},\qquad
 Q_1=1-\frac{x}{5},\quad Q_2=1-\frac{x}{8}-\frac{x^2}{5}.
\end{equation}
We verify \eqref{minor} by rational arithmetic. The coefficients of $2^{18}P$
in ascending order form a symmetric sequence with first five entries
\[
 262144,\quad 2195456,\quad 8037376,\quad 16732544,\quad21482185.
\]
For $k=1,2$ write $q_j=[x^j]Q_k$, $p_j=[x^j]P$, extending the
lists by zeros. The coefficients of $P^2-(1+x)^{17}Q_k^2$ in
the ordinary and degree-$d$ Bernstein bases, $d=17+2k$, are
respectively
\[
 a_i=\sum_{j=0}^i p_jp_{i-j}
 -\sum_{j,l=0}^k q_jq_l\binom{17}{i-j-l},\qquad
 B_j=\sum_{i=0}^j a_i\frac{\binom ji}{\binom di}.
\]
Here out-of-range binomial coefficients are zero. Substitution gives
\[
\begin{array}{c|c|c|c|c}
 k&d&B_0,\dots,B_{k-1}& B_k &\min_{k<j\le d} B_j\\ \hline
 1&19&0&3/380&5249/182400\\
 2&21&0,\ 0&61/134400&8991/3404800
\end{array}
\]
Since $\sum_{j=0}^d B_j\binom dj x^j(1-x)^{d-j}$ is nonnegative,
this proves \eqref{minor}.

The bound $A\ge Q_1$ alone gives $r^2/2+H\ge0$. In the integral
of \eqref{pot} use $Q_2$ up to $s^2=\min(x,3/8)=:v$. The gain is
\[
 \int_0^{\sqrt v}\left(\frac{3s^2}{40}-\frac{s^4}{5}\right)
 \frac{ds}{s}=\frac{3v}{80}-\frac{v^2}{20}\ge\frac9{1280}x,
\]
by considering $x\le3/8$ and $x\ge3/8$ separately.
Finally, let $\delta=\dist(r\omega,\Gamma)$. Integrating along
a unit arc starting at a nearest point of $\Gamma$ gives
\[
 A(r,\omega)\ge\frac1{4\pi}\int_0^1\frac{ds}{\delta+s}.
\]
The integral term of \eqref{pot} is bounded below by $-r^2/10$
by \eqref{minor}. This proves the divergence.
\end{proof}

\subsection{Three fins and three weighted semicircles}
We take $N=3$ and $w$ as in \eqref{w}. In this case the odd moments
of order greater than one need not vanish.

\begin{lemma}\label{newton3}
For $0\le r<1$ and $\omega\in\sph$,
\[
 \tfrac12 r^2+H(r,\omega)\ge\tfrac3{200}r^2 .
\]
Also $H(r,\omega)\to+\infty$ uniformly as $\dist(r\omega,\Gamma)\to0$.
\end{lemma}

\begin{proof}
Let $Y$ have law $\mu$. Write $X=\sqrt{1-\omega_3^2}$ and denote
the azimuth of $\omega$ by $\phi$. Then
\[
 T=\omega\cdot Y=\omega_3\cos s+X\sin s\,\alpha,\qquad
 \alpha=\cos(\phi-2\pi j/3),
\]
where $j$ is uniform on $\{0,1,2\}$ and $s$ is independent with
density $w(s)/\pi$ on $[0,\pi]$. We have $\E T=0$.
For fixed $r,s,X$ the integrand of $A$ as a function of $\alpha$ has
nonnegative third derivative. Its quadratic Hermite interpolant
at $-1$ and $1/2$ (the latter a double node) is a lower bound by
the sign of $(\alpha+1)(\alpha-1/2)^2$. The expectation of this quadratic
is independent of $\phi$ since $\E\alpha=0$ and $\E\alpha^2=1/2$.
Equality holds at a bisecting azimuth, where the three values are
$-1,1/2,1/2$. For fixed $X$ this azimuth minimizes $A$ at every radius, hence also $H$. We work at this azimuth for the rest of the
estimate.

Set $v=r/(1+r)\in[0,1/2)$ and $M_j(X)=\E(1+T)^j$. Factoring
$(1+r)^2$ from the squared distance gives
\[
 A=(1-v)\sum_{j\ge0}\frac{\binom{2j}j}{2^j}
                 M_j(X)\,v^j(1-v)^j .
\]
All terms are nonnegative. The constant term in the sum contributes
$-2v+\log(1-v)$ to $H$, since $dr/r=dv/[v(1-v)]$.
For $j\ge1$ the corresponding radial factor in $H$ is
\begin{align*}
 B_j(v)&=2v^j(1-v)^{j+1}+\int_0^v t^{j-1}(1-t)^j\,dt\\
 &=\sum_{i=0}^{j+1}(-1)^i
 \left(2\binom{j+1}i+\frac{\binom ji}{j+i}\right)v^{j+i}.
\end{align*}
In particular $B_j\ge0$. A binomial coefficient out of range denotes zero.

For $I_{p,q}=\pi^{-1}\int_0^\pi\sin^p s\cos^{2q}s\,ds$ one has
\[
 I_{0,q}=4^{-q}\binom{2q}q,\quad
 I_{1,q}=\frac{2}{\pi(2q+1)},\quad
 I_{p,q}=\frac{p-1}{p+2q} I_{p-2,q}\quad(p\ge2).
\]
Define $J_{p,q}$ by this recursion with $1/\pi$ replaced by
$106/333$ in $I_{1,q}$. Expanding the moments, put
\[
 \widehat M_j(X)=
 \sum_{p+2q\le j}\binom jp\binom{j-p}{2q}
 \frac{(-1)^p+2^{1-p}}{3}\,
 X^p(1-X^2)^q
 \big(\tfrac14 J_{p,q}+2J_{p+4,q}\big).
\]
Replacing $J$ by $I$ gives $M_j$. Odd powers of $\cos s$ vanish
by reflection. For odd $p$ the azimuthal factor is nonpositive
and $106/333>1/\pi$. Thus $\widehat M_j\le M_j$ on $[0,1]$.

Truncate the nonnegative series at $j=12$ and bound the tail of
$-\log(1-v)$ by $2v^{13}/13$ after its twelfth term. We obtain
\[
 H\ge P(v,X):=-2v-\sum_{j=1}^{12}\frac{v^j}{j}-\frac{2v^{13}}{13}
 +\sum_{j=1}^{12}\frac{\binom{2j}j}{2^j}\widehat M_j(X) B_j(v).
\]
Since $\widehat M_1=1$, the constant and linear terms vanish.
With $u=2v$, the following is a polynomial of bidegree at most $(25,12)$,
\[
 Q(u,X)=\frac12+\left.\frac{(1-v)^2}{v^2}P(v,X)\right|_{v=u/2}.
\]
It bounds $(r^2/2+H)/r^2$ from below. To verify the bound on
the entire unit square, write $q_{ij}=[u^i X^j]Q$. Its Bernstein
coefficients in degrees $(25,12)$ are
\[
 D_{mn}=\sum_{i=0}^m\sum_{j=0}^n q_{ij}
  \frac{\binom mi\binom nj}{\binom{25}i\binom{12}j}.
\]
Substitution of the finite sums above gives
\[
 \min_{m,n}D_{mn}=D_{25,12}=
 \frac{3308370400609690343190059}{207525663303361626447544320}
 >\frac{3}{200}.
\]
The tensor products of the two Bernstein bases are nonnegative
and sum to one. This proves the inequality (at $r=0$ it is immediate).
The ancillary file \texttt{anc/check\_fins.py} gives the exact rational
computations in Lemmas~\ref{newton4} and~\ref{newton3} and in
Section~\ref{sec:uniform}.

For the final assertion, following a semicircle from a nearest point
for one unit of length gives
$A\ge(12\pi)^{-1}\log(1+1/\dist(r\omega,\Gamma))$ since $w\ge1/4$.
Jensen's inequality gives $A\ge(1+r^2)^{-1/2}\ge1-r^2/2$.
This bounds the integral in \eqref{pot} from below and proves
the divergence.
\end{proof}

\section{The maximum in the ball}\label{sec:transfer}
\subsection{A quadratic bound for the limiting solution}
In this section $R=10$, and the widths are as in Theorems~\ref{fourthm}
and~\ref{threethm}.

\begin{lemma}\label{gap}
We have $U(0)>0$ and, for $x\in\overline B\setminus\Gamma$,
\[
 4\pi\bigl(U(0)-U(x)\bigr)\ \ge\ c_N |x|^2,\qquad
 c_4=\frac{1}{300},\quad c_3=\frac{1}{250}.
\]
Moreover, $U(x)\to-\infty$ uniformly as $x$ approaches $\Gamma$
from $\overline B\setminus\Gamma$.
\end{lemma}

\begin{proof}
For $\ell\ge0$ let $h_\ell(r)=r^\ell b_\ell(r)$ be the regular solution
of the radial equation
\[
 -(r^2h_\ell')'+\ell(\ell+1)h_\ell=\lambda r^2h_\ell,\qquad
 b_\ell(0)=1 .
\]
Integration gives
\begin{equation}\label{b}
 -b_\ell'(r)=\lambda r^{-2\ell-2}\int_0^r s^{2\ell+2}b_\ell(s)\,ds,
 \qquad
 1-\frac{\lambda r^2}{2(2\ell+3)}\le b_\ell(r)\le1 .
\end{equation}
Indeed, up to a first zero the identity gives
$0\le-b_\ell'(r)\le\lambda r/(2\ell+3)$, and integration excludes a
zero on $[0,1]$. In particular $h_0'(1)<0$ and
$h_\ell'(1)\ge(99/100)\ell$ for $\ell\ge1$, by \eqref{lambda}.

Let $P_\ell$ be the Legendre polynomial normalized by $P_\ell(1)=1$
and put $m_\ell(\omega)=\int_\Gamma P_\ell(\omega\cdot y)\dmu(y)$.
The spherical harmonic expansion of \eqref{dual} is
\begin{equation}\label{series}
 4\pi U(r\omega)=-
 \sum_{\ell=0}^\infty (2\ell+1)
 \frac{h_\ell(r)}{h_\ell'(1)}m_\ell(\omega),\qquad 0\le r<1 .
\end{equation}
To see the normalization, take $f=g(r)Y(\omega)$ with $g$ smooth and
compactly supported in $(0,1)$ and $Y$ a real spherical harmonic of
degree $\ell$. Then $G_\lambda f=v(r)Y(\omega)$ with $v'(1)=0$.
Green's identity in the radial equation gives
$\int_0^1 h_\ell g\,r^2dr=h_\ell'(1)v(1)$. Using \eqref{dual} and
summing over an orthonormal basis of each degree proves \eqref{series}
by the addition formula. The estimates in \eqref{b} give absolute
convergence on compact subsets of $B$.

In both cases $m_0=1$ and $m_1=0$. For four fins this follows
from central symmetry, and for three fins from the threefold rotation
and reflection across the equator.

Thus $4\pi U(0)=-1/h_0'(1)>0$. The degree zero contribution to
$4\pi(U(0)-U(r\omega))$ is
\[
 \frac{1-b_0(r)}{-b_0'(1)}\ge\frac{r^2}{2},
\]
since $-b_0'(s)/s=\lambda\int_0^1 t^2 b_0(st)\,dt$ is decreasing.
By the generating function for the Legendre polynomials,
\[
 H(r,\omega)=\sum_{\ell\ge2}\frac{2\ell+1}{\ell}\,
               r^\ell m_\ell(\omega).
\]
For $\ell\ge2$ the difference between the two radial factors satisfies
\begin{align*}
 0\le \frac{h_\ell(r)}{h_\ell'(1)}-\frac{r^\ell}{\ell}
 &=\frac{r^\ell\{\ell[b_\ell(r)-b_\ell(1)]-b_\ell'(1)\}}
            {\ell h_\ell'(1)}\\
 &\le \frac{\lambda r^\ell\{\ell(1-r^2)/2+1\}}
              {(2\ell+3)\ell h_\ell'(1)} .
\end{align*}

It follows that the absolute error in replacing the positive-degree
terms of $4\pi(U(0)-U(r\omega))$ by $H$ is at most
$(100\lambda/99)r^2 S_N(r)$, where we may take
\[
 S_N(r)=\sum_{\ell\ge2}\|m_\ell\|_\infty r^{\ell-2}
 \left(\frac{1-r^2}{2\ell}+\frac1{\ell^2}\right).
\]

\smallskip
\noindent\emph{Four fins.}
All odd $m_\ell$ vanish. The second moment of $\omega\cdot y$
is $(1+\omega_3^2)/4$, so
\[
 m_2(\omega)=\frac{3\omega_3^2-1}{8},\qquad |m_2|\le\frac14 .
\]
Using $|m_\ell|\le1$ for the other even degrees and collecting
powers of $r$ gives
\begin{align*}
 S_4(r)&\le \frac{2-r^2}{16}+
 \sum_{\substack{\ell\ge4\\\ell\ {\rm even}}}r^{\ell-2}
 \left(\frac{1-r^2}{2\ell}+\frac1{\ell^2}\right)\\
 &=\frac18+\frac{r^2}8-
 \sum_{\substack{\ell\ge6\\\ell\ {\rm even}}}
 \frac{2r^{\ell-2}}{\ell^2(\ell-2)}\le\frac14 .
\end{align*}
By Lemma~\ref{newton4} and \eqref{lambda},
\[
 4\pi(U(0)-U(r\omega))\ge
 \left(\frac9{1280}-\frac{100}{99\cdot75\cdot4}\right)r^2
 >\frac{r^2}{300}\qquad (0<r<1).
\]

\noindent\emph{Three fins.}
We use $|m_\ell|\le1$ for every $\ell\ge2$, including the odd degrees.
Collecting powers of $r$ gives
\begin{align*}
 S_3(r)&\le \sum_{\ell\ge2} r^{\ell-2}
 \left(\frac{1-r^2}{2\ell}+\frac1{\ell^2}\right)\\
 &=\frac12+\frac5{18}r-
    \sum_{\ell\ge4}\frac{2r^{\ell-2}}{\ell^2(\ell-2)}
 \le\frac79 .
\end{align*}
By Lemma~\ref{newton3} and \eqref{lambda},
\[
 4\pi(U(0)-U(r\omega))\ge
 \left(\frac{3}{200}-\frac{100\cdot7}{99\cdot75\cdot9}\right)r^2
 >\frac{r^2}{250}.
\]

In each case the uniform error bound and the divergence of $H$
give the second assertion. Both conclusions extend to the rest of
the closed ball by continuity away from $\Gamma$.
\end{proof}

\subsection{Passage to positive thickness}\label{sec:pos}
\begin{proof}[Completion of the proofs of Theorems~\ref{fourthm} and~\ref{threethm}]
By Lemma~\ref{compact}, $U_\eps(0)>0$ for small $\eps$. Simplicity
implies invariance of $U_\eps$ under every symmetry fixing the origin,
since the value at zero fixes the scalar. In the four-fin case central
inversion gives $\nabla U_\eps(0)=0$. In the three-fin case rotation
through $2\pi/3$ and reflection across the equator give the same conclusion.

By Lemma~\ref{gap}, $D^2U(0)\le-(c_N/2\pi)I$. Hence there is a
$\rho\in(0,1/2)$ such that, for all sufficiently small $\eps$,
\[
 D^2U_\eps(x)\le-\frac{c_N}{4\pi}I,\qquad |x|\le\rho .
\]
It follows that $U_\eps(0)>U_\eps(x)$ for $0<|x|\le\rho$.

It remains to exclude maxima near $\Gamma$ and on the fins.
By Lemma~\ref{gap}, choose $d\in(0,1/4)$ such that $U<-1$ on
\[
 S_d^*=\{x\in\overline B:\dist(x,\Gamma)=d\}.
\]
For sufficiently small $\eps$, $U_\eps<0$ on $S_d^*$ by
Lemma~\ref{compact}, and
$T_\eps\subset\{x:\dist(x,\Gamma)<d\}$ by Section~\ref{sec:limits}.

The positive set of $U_\eps$ in $\Om$ is connected by Courant's
nodal domain theorem. In this case one can also see this directly.
If there were two positive components, the restrictions of $U_\eps$
to them, extended by zero, would belong to $H^1(\Om)$ and have
Rayleigh quotient $\leps$. Indeed, on either component one can first
take $(U_\eps-\delta)_+$ there and zero elsewhere, for $\delta>0$.
This function is locally Sobolev on $\Om$ since $U_\eps$ vanishes
on the relative boundary of the component. Its gradient is bounded
in absolute value by $|\nabla U_\eps|$, and passage to the limit
gives the assertion on $H^1$. Using the restriction as a test
function gives the Rayleigh quotient. A nonzero linear combination
of the two restrictions with mean zero would then be a first
nonconstant eigenfunction vanishing on the negative set of $U_\eps$,
contrary to simplicity.

Any path in $\Om$ from 0 to a point outside $B$ must first reach
$\partial B$ through $T_\eps$, and hence cross $S_d^*$. Since
$\{U_\eps>0\}$ is open and connected, we obtain
\[
 \{x\in\Om:U_\eps(x)>0\}
 \subset\{x\in B:\dist(x,\Gamma)>d\}.
\]
On a bounded Lipschitz domain a Neumann eigenfunction is continuous
up to the boundary \cite{Nittka}. Thus every positive point of
$\overline{\Om}$ belongs to $\{x\in\overline B:\dist(x,\Gamma)\ge d\}$.
On the part of this compact set where $|x|\ge\rho$,
Lemmas~\ref{compact} and~\ref{gap} give
\[
 U_\eps(0)-U_\eps(x)\ge c_N\rho^2/(4\pi)+o(1)>0
\]
uniformly in $x$. This proves the two theorems.
\end{proof}

\begin{remark}\label{rem:thickness}
The proof requires much smaller values of $\eps$ than those in
the figures. In fact the two requirements
\[
 U<-1\ \hbox{on } S_d^*,\qquad T_\eps\subset\{x:\dist(x,\Gamma)<d\}
\]
imply
\[
 \eps<d<10^{-337}\quad(N=4),\qquad
 \eps<d<10^{-1000}\quad(N=3).
\]
The inequality $\eps<d$ follows by considering an equatorial point
at chordal distance $d$ from $e_0$. These necessary conditions for the argument give no sufficient
numerical threshold for either theorem.

Taking
$g(r)=\log r-(r^2-1)/200$ in the variational formula for \eqref{dn}
gives $\lambda<1/82$: direct integration with
$2.3025<\log10<2.3026$ gives $\int_1^{10}r|g'|^2\,dr<1.563$
and $\int_1^{10}rg^2\,dr>128.3$. Hence
$4\pi U(0)\ge3/\lambda>246$ by \eqref{b}.
Set $r=1-d$ and $\omega=Y_0(s_0)$, where $s_0=\pi/2$ for $N=4$
and $s_0=1/10$ for $N=3$. Write $D_j(s)=|r\omega-Y_j(s)|$.
Since $D_j\ge D_0$ and
\[
 D_0(s)^2=d^2+4r\sin^2((s-s_0)/2),\qquad
 D_0(s)\ge |s-s_0|/2,
\]
we have
\[
 \int_0^\pi\frac{ds}{D_0(s)}
 \le 2+\frac{2}{\sqrt r}\log\cot(d/4)
 \le 2\log(1/d)+8 .
\]
Indeed, split the integral at $|s-s_0|=d$ and use
$r^{-1/2}\le1+d$. For $N=4$, $D_j\ge1$ for $j\ne0$.
For $N=3$ we have $w(s)\le0.251+3|s-s_0|$ and, for $j\ne0$,
\[
 D_j(s)\ge\max(d,r\sin s_0,\sin s)\ge\max(1/12,\sin s)
\]
by the reverse triangle inequality and projection onto $e_0$ and $e_j$.
Thus $\int_0^\pi w(s)/D_j(s)\,ds\le 3\pi+8/3$ for $j\ne0$ in
the latter case. By \eqref{mu},
\[
 A(r,\omega)\le
 \begin{cases}
 (2\pi)^{-1}\log(1/d)+2,&N=4,\\
 \dfrac{2\cdot0.251}{3\pi}\log(1/d)+5,&N=3.
 \end{cases}
\]
Also, by integration,
\[
 \int_0^r\frac{A(t,\omega)-1}{t}\,dt
 =\int_\Gamma\log\frac{2}{1-r\omega\cdot y+|r\omega-y|}\,d\mu(y)
 \le\log 4+\frac{9}{2\pi}<3 .
\]
Here we used $D_j(s)\ge|s-s_0|/2$, $w\le9/4$ and
$\int_{-1}^1\log(1/|t|)\,dt=2$. By \eqref{b} the degree zero
term in the proof of Lemma~\ref{gap} is at most
$1/(2(1-\lambda/6))$, and the error there is less than $0.02$.
Since $r\omega\in S_d^*$, it follows that
\[
 258<4\pi(U(0)-U(r\omega))<2A(r,\omega)+2 .
\]
The asserted bounds on $d$ follow.
\end{remark}

\section{One slab and two perpendicular slabs}\label{sec:variants}
\subsection{A single slab gives a saddle}

Replace the pair of perpendicular slabs in \eqref{four} by a single slab. Put
\[
 E_\eps=B\cup\{x:|x|<10,\ |x_3|<\eps\}.
\]
\begin{theorem}\label{one}
For all sufficiently small $\eps>0$ the first positive Neumann
eigenvalue of $E_\eps$ is simple. Its eigenfunction can be chosen
positive at the origin, which is a nondegenerate saddle point.
The domain satisfies \eqref{nb} with $E_\eps$ in place of $\Om$.
\end{theorem}
\begin{proof}
The ball and the truncated slab are convex and contain zero. At
an intersection of the planar faces with either sphere, both surfaces
are graphs in the radial direction, so the domain is Lipschitz.
The complement $\{|x|\ge10\}\cup\{|x|\ge1,\ |x_3|\ge\eps\}$
is preserved by increasing the absolute value of any coordinate,
so the argument of Section~\ref{sec:fourgeom} proves \eqref{nb}.
Parametrize $E_\eps\setminus\overline B$ by
\[
 X=(p\cos s,p\sin s,\eps z),\qquad p=\sqrt{r^2-\eps^2 z^2},
 \quad 1<r<10,\quad s\in\R/(2\pi\mathbb Z),\quad -1<z<1.
\]
Here $J=\eps r$ and the estimates \eqref{coord} hold. In
\eqref{measure} we have $a=4\pi\eps$ and $\mu$ is uniform on the
equator. Thus the proofs of Lemmas~\ref{shell} and \ref{compact}
apply directly, with $s$ periodic and no identifications between fins.
The radial problem \eqref{dn}, the normalization in Section~\ref{sec:ball} and
the expansion \eqref{series} are unchanged apart from the measure
and $a$. In particular $U(0)>0$ and $U_\eps(0)>0$ for small $\eps$.

The odd harmonics vanish. In the axial and equatorial directions
we have $m_2(\mathbf a_3)=-1/2$ and $m_2(\mathbf a_1)=1/4$, respectively.
The coefficient of $r^2$ in $4\pi(U(0)-U(r\omega))$ is
\[
 \frac{\lambda}{6(-b_0'(1))}+\frac{5m_2(\omega)}{h_2'(1)}.
\]
By \eqref{b}, the first term is positive and at most
$1/[2(1-\lambda/6)]<0.51$, and $0<h_2'(1)\le2$.
The coefficient is negative in the axial direction and positive
in all equatorial directions. Axial symmetry and reflection in the
equator diagonalize the Hessian in these coordinates. The signature
persists by $C^2$ convergence. Central inversion and simplicity
give $\nabla U_\eps(0)=0$, as required.
\end{proof}

In particular, two slabs are the minimum for a strict central hot spot
within the family of a unit ball and a positive number of thin slabs
about planes through zero, truncated at radius ten. This comparison
concerns the first positive eigenvalue and sufficiently small thickness.

\subsection{A centered hot spot with trivial symmetry group}\label{sec:trivial}

\begin{theorem}\label{trivial}
There is a bounded Lipschitz domain in $\R^3$, starlike about zero
and satisfying \eqref{nb}, whose only Euclidean isometry onto itself
is the identity. Zero is both its centroid and the unique center
of a largest inscribed ball. The first positive Neumann eigenvalue
is simple, and a corresponding eigenfunction has its unique global
maximum at zero, with negative definite Hessian there.
\end{theorem}

\begin{proof}
Use $\Om$ from \eqref{four}. Fix $\eps>0$ sufficiently small for the proof of Theorem~\ref{fourthm},
including the strict concavity and separating surface in Section~\ref{sec:pos}.
Throughout this proof $\eps$ stays fixed.

Let $M$ be a symmetric matrix with distinct diagonal entries and
all off-diagonal entries nonzero. Write
\[
 \Phi(\omega)=(\omega_1,\omega_2,\omega_3,\omega_1^3,\omega_2^3,
             \omega_3^3,\omega_1\omega_2\omega_3).
\]
For $b\in\mathbb S^6\subset\R^7$ and small $\delta>0$ set
\[
 q_b(\omega)=C+\omega^{\mathsf T}M\omega+b\cdot\Phi(\omega),
 \qquad R_b(\omega)=10-\delta q_b(\omega)
\]
with $C$ fixed so large that $q_b>1$ uniformly. Let $C_b$ be the
open body with radial function $R_b$, and put $\mathcal D_b=\Om\cap C_b$.
The parameter $\delta$ is suppressed in this notation.
Uniformly in $b$ we have $B(0,9)\subset C_b\subset B(0,10)$, and
$C_b$ is strictly convex. Indeed, take $0\le\chi\le1$ smooth and
supported in $(8,12)$, equal to one on $[9,11]$. The function
\[
 |x|^2-100+\chi(|x|)(20\delta q_b(\omega)-\delta^2 q_b(\omega)^2),
 \qquad \omega=x/|x|,
\]
with the perturbation taken to be zero near $0$, has Hessian
$2I+O(\delta)$ and negative set $C_b$.

For $\eps<1/\sqrt3$ the inradius of $\Om$ is one and the incenter
is unique. For $0<|x|\le1$, choose $y=(\pm1,\pm1,\pm1)/\sqrt3$
with signs matching $x$. Then $y\in\Om^c$ and
$|x-y|^2\le1+|x|^2-2|x|/\sqrt3<1$. For $|x|\ge1$ increase
$|x_1|,|x_2|$ to at least $\eps$ if necessary, reaching the
complement at cost at most $\sqrt2\eps$. The same conclusion holds
in $\mathcal D_b$ because it still contains $B$. Moreover, if $B(x,q)\subset
\mathcal D_b$ then $q\le1$. Both $B(0,q)$ and $B(x,q)$ lie in $C_b$, so
convexity and \eqref{nb} give $B(tx,q)\subset \mathcal D_b$. This proves
the distance assertion.

Every isometry of $\mathcal D_b$ fixes the unique incenter. The planes containing relatively
open parts of the boundary have unit normals $\pm\mathbf a_1$ and
$\pm\mathbf a_2$, since the outer surface is strictly convex.
Thus the isometry is a signed permutation $Q$ of the
type in Section~\ref{sec:fourgeom}. For directions with
$\min(|\omega_1|,|\omega_2|)<\eps/10$ the outer radius of $\mathcal D_b$
is $R_b(\omega)$, and the same holds at $Q\omega$. Hence
$q_b(Q\omega)=q_b(\omega)$ on an open set, and therefore on the
entire sphere by analyticity. The even part gives
$Q^{\mathsf T} M Q=M$. The distinct diagonal entries exclude any
nonidentity permutation and the off-diagonal entries force all signs
to agree. Inversion is excluded since $b\cdot\Phi$ is not identically
zero. Indeed the seven functions are linearly independent, as seen
by separating the four different sign characters and then varying
each coordinate. Thus every member of the family has trivial symmetry.

To keep the slab faces fixed as sets, we use diffeomorphisms $\Psi_b$ taking
$\Om$ onto $\mathcal D_b$, fixed on $B(0,8)$, continuous in $b$ and tending
to the identity in $C^1$ uniformly as $\delta\downarrow0$. To see
this, choose a smooth even $\beta$ taking values in $[0,1]$, zero
on $[-1,1]$ and one for $|s|\ge2$. Set
\[
 V=(\beta(x_1)x_1,\beta(x_2)x_2,x_3),\qquad
 H_s(x)=|x|-10+s\delta q_b(x/|x|),\quad 0\le s\le1 .
\]
On $8<|x|<12$, $V\cdot\nabla|x|\ge (|x|^2-8)/|x|$.
Use the flow, up to time one, of the time-dependent vector field
\[
 W_s=-\frac{\delta\chi(|x|)q_b(x/|x|)}{V\cdot\nabla H_s}\,V
\]
on that annulus, extended by zero. Its denominator stays positive
there. The field is tangent to the four planes bounding the slabs and
$\partial_s H_s+\nabla H_s\cdot W_s=0$ near $H_s=0$. The flow
therefore transports exactly the outer cutoff and preserves the
slabs. This also gives the Lipschitz property of $\mathcal D_b$.

Pull back the energy and mass forms by $\Psi_b$. Their coefficients
are uniformly elliptic or positive, continuous in $b$ in the uniform
norm, and converge uniformly to the original ones as $\delta\to0$.
The min--max principle applied to the first three eigenvalues, counting
zero, preserves the positive spectral gap on either side of the first
positive eigenvalue. For eigenfunctions normalized to have squared
norm one, bounded energy and Rellich compactness give subsequential
$L^2$ convergence on the fixed domain. Passing to the limit in the
weak equation identifies each limit up to sign by simplicity. On
compact subsets of $\overline B\setminus\Gamma$ away from the actual
openings and their rims, local interior and smooth Neumann estimates
give $C^2$ convergence, since the domain is unchanged there. In particular the value at zero is nonzero for
all small $\delta$, uniformly in $b$. Choose the positive sign there
and denote the resulting eigenfunction by $u_b$. The same sequential
argument at fixed small $\delta$ gives continuity of $\nabla u_b(0)$
in $b$.

Since $\mathcal D_{-b}=-\mathcal D_b$, our normalization gives $u_{-b}(x)=u_b(-x)$.
The map
\[
 b\longmapsto\left(\nabla u_b(0),\ \int_{\mathcal D_b}x\,dx\right)
 \quad\text{from }\mathbb S^6\text{ to }\R^6
\]
is continuous and odd. The Borsuk--Ulam theorem gives a zero.
For this $b$ the centroid and the critical point coincide with the
incenter.

Finally take $\delta$ small enough, uniformly in $b$, that the
strict concavity on $\overline{B(0,\rho)}$, the negativity on $S_d^*$
and the strict inequality $u_b(x)<u_b(0)$ on
$\{x\in\overline B:\dist(x,\Gamma)\ge d,\ |x|\ge\rho\}$ of
Section~\ref{sec:pos} persist by the preceding convergence. The openings are
unchanged. By the connectedness argument of Section~\ref{sec:pos},
$\{u_b>0\}\subset\{x\in B:\dist(x,\Gamma)>d\}$. For the chosen
$b$, strict concavity on $\overline{B(0,\rho)}$ and $\nabla u_b(0)=0$
give the assertion.
\end{proof}

\section{Three fins of constant width}\label{sec:uniform}
We return to \eqref{three} with $w\equiv1$ and $b=0$.
In this section the width is $2\eps$, the outer radius $R$ may vary, and the directions
$e_j$ are those of Section~\ref{intro:three}.

Let $p$ be any of the three unit equatorial vectors halfway between
two adjacent fins. Thus $p$ is opposite the direction of the remaining fin.

\begin{theorem}\label{thm:uniform}
Fix the outer radius $R$ so that the lowest radial eigenvalue $\lambda$
on the fins is less than the first positive Neumann eigenvalue $\lambda_B$
of the unit ball. This includes $R=10$.
For all sufficiently small $\eps$ the first positive Neumann eigenvalue
is simple. The corresponding eigenfunction, chosen positive at
the origin, attains its maximum
precisely at the three points $-e_0,-e_1,-e_2$ on the unit sphere.
For $R=10$ the origin is nevertheless a strict local maximum.
\end{theorem}

This statement concerns the maximum for the indicated choice of sign.
We make no assertion here about the minimum.

\begin{proof}
For constant thickness the measure $\mu$ in the limit of
Lemmas~\ref{shell} and~\ref{compact} is normalized arclength on the
three semicircles $\Gamma$. The proofs of the two lemmas require only $\lambda<\lambda_B$.
The Rayleigh quotient of $x_1(1-|x|^2/3)$ on $B$ gives
$\lambda_B\le360/83<9/2$. Define
\[
 W_\lambda(r,\omega)=4\pi\bigl(U(0)-U(r\omega)\bigr).
\]
We show that at each radius $0<r\le1$ the minimum over $\omega$
occurs precisely at $-e_0,-e_1,-e_2$, and that
\begin{equation}\label{eq:unifrad}
 W_\lambda(r,p)-W_\lambda(1,p)\ge (1-r^2)^2/192,
 \qquad 0\le r\le1 .
\end{equation}

\subsection*{Positive mixtures of Poisson kernels}
Let $Y$ have law $\mu$, write $T_\omega=\omega\cdot Y$ and put
$m_\ell(\omega)=\mathbb E P_\ell(T_\omega)$.
In particular $m_1=0$. By \eqref{series},
\[
 W_\lambda(r,\omega)=\frac{1-b_0(r)}{-b_0'(1)}
 +\sum_{\ell\ge2}(2\ell+1)m_\ell(\omega)r^\ell
           \frac{b_\ell(r)}{h_\ell'(1)} .
\]
The bounds in \eqref{b} hold since $\lambda<9/2$.
The denominator $h_1'(1)$ is positive for $\lambda<\lambda_B$,
since it is positive at $\lambda=0$ and a zero would give a
Neumann eigenfunction of degree one. In fact $h_\ell'(1)=b_\ell(1)(\ell-d_\ell(1))$
with $d_\ell(1)<1$ for $\ell\ge2$, so the radial Green identity
and compact convergence used in \eqref{series} still apply. Also $4\pi U(0)=-1/b_0'(1)>0$.

Call a sequence $(a_\ell)_{\ell\ge2}$ a moment sequence if
$a_\ell=\int_0^1 s^{\ell-2}\,d\nu(s)$ for some finite nonnegative
measure $\nu$. Such sequences are closed under addition, multiplication
(use the product of the two variables), shifts $\ell\mapsto\ell+1$,
and pointwise limits with finite entries. The last assertion follows
by weak compactness since $a_2$ is the total mass.
Both $1/\ell$ and $1/(2\ell+3)$ are moment sequences, by elementary
integration. We claim that for fixed $r\in[0,1]$ both
\begin{equation}\label{eq:unifmom}
 \frac{b_\ell(r)}{h_\ell'(1)}-\frac1\ell,
 \qquad
 G_\ell(r)=\frac{\ell b_\ell(r)+r b_\ell'(r)}{h_\ell'(1)}-1
\end{equation}
are moment sequences.

Indeed, set $d_\ell(r)=-r b_\ell'(r)/b_\ell(r)$.
The regular power series
\[
 b_\ell(r)=\sum_{j=0}^{\infty}
 \frac{(-\lambda r^2)^j}
 {2^j j!\,\prod_{k=1}^j(2\ell+2k+1)}
\]
gives $b_\ell'=-\lambda r b_{\ell+1}/(2\ell+3)$ and
$b_\ell=b_{\ell+1}+r b_{\ell+1}'/(2\ell+3)$, whence
\[
 d_\ell(r)=\frac{\lambda r^2}{2\ell+3-d_{\ell+1}(r)}.
\]
For $\ell\ge2$, \eqref{b} implies
$0\le d_\ell(r)\le\lambda/(2\ell+3-\lambda/2)<1$.
Starting with the zero sequence, iterate the displayed recursion
simultaneously in all degrees. The map is a contraction on sequences
with values in $[0,1]$ in the supremum norm, with constant at most
$(9/2)/6^2=1/8$. Expanding each denominator geometrically shows
inductively that each iterate is a power series in $r^2$ with
moment sequences as coefficients, converging also at $r=1$.
Consequently both $d_\ell(r)$ and $d_\ell(1)-d_\ell(r)$
are moment sequences on passing to the limit.
The identity
\[
 B_\ell=\frac{b_\ell(r)}{b_\ell(1)}
 =\exp\left(\int_r^1 d_\ell(t)\,\frac{dt}{t}\right)
\]
shows that $B_\ell-1$ is one as well, by Riemann sums and the
exponential series. The integral converges even at $r=0$.
Finally $(\ell-d_\ell(1))^{-1}$ is a moment sequence by geometric
expansion, with first term $1/\ell$. This proves \eqref{eq:unifmom}
since $b_\ell(r)/h_\ell'(1)=B_\ell/(\ell-d_\ell(1))$ and
\[
 G_\ell(r)=B_\ell-1+B_\ell\,
 \frac{d_\ell(1)-d_\ell(r)}{\ell-d_\ell(1)} .
\]

For $0\le q<1$ put
$K_q(t)=(1-q^2)(1-2qt+q^2)^{-3/2}$.
The Legendre generating function gives, for any moment sequence
and $0<r<1$,
\begin{equation}\label{eq:unifmix}
 \sum_{\ell\ge2}(2\ell+1)m_\ell(\omega) r^\ell a_\ell
 =r^2\int_0^1
 \frac{\mathbb E K_{rs}(T_\omega)-1}{(rs)^2}\,d\nu(s).
\end{equation}
The integrand at $s=0$ is defined by continuity. Absolute convergence
justifies integration term by term.

\subsection*{Angular comparison}
For any smooth $f$ on $[-1,1]$ with $f''>0$ and $f'''>0$,
$\mathbb E f(T_\omega)$ is minimized exactly at $\omega=p$
and its two rotations. To see this write
\[
 T_\omega=\cos\gamma\cos\theta+a\sin\gamma\sin\theta,
 \qquad a=\cos(\phi-2\pi j/3).
\]
Here $(\gamma,\phi)$ are the colatitude and azimuth of $\omega$
measured from a fin, $\theta$ is uniform on $[0,\pi]$ and $j$ is
independent and uniform on $\{0,1,2\}$. By reflection we take
$0\le\gamma\le\pi/2$. At fixed $\gamma,\theta\in(0,\pi)$
interpolate the function of $a$ by a quadratic at $-1$ and
at $1/2$ with multiplicity two. The remainder has the sign of
$(a+1)(a-1/2)^2$, so the quadratic is a lower bound.
Its mean is independent of $\phi$ since
$\mathbb E a=0$, $\mathbb E a^2=1/2$. Equality occurs precisely
for the three bisecting azimuths, where $a$ takes the values
$-1,1/2,1/2$.

For such an azimuth write $t=T_\omega$. Then
$\partial_\gamma t=-a\partial_\theta t-(1-a^2)\sin\gamma\cos\theta$.
On integrating the first term of $f'(t)\partial_\gamma t$ in
$\theta$, the endpoint contributions cancel in the average over $a$.
The remaining integral is strictly negative when $0<\gamma<\pi/2$,
by pairing $\theta$ with $\pi-\theta$ and using that $f'$ increases.
Thus the minimum occurs on the equator.

Apply this to $K_q$ for $q>0$ and use
\eqref{eq:unifmom}--\eqref{eq:unifmix}. The contribution of
$1/\ell$ alone gives strictness, since its measure is $s\,ds$.
As $r\uparrow1$ strictness persists at each fixed $\omega$ other
than the three minimizers, by retaining $1/4\le s\le1/2$ in the
difference of the two integrals.

In fact this part alone gives a positive definite angular Hessian of
$W_\lambda(1,\cdot)$ at each $p$. For $f=K_q$, $1/4\le q\le1/2$,
the second derivative of $\mathbb E f(t)$ in $\gamma$ at the equator,
by the preceding differentiation, is
\[
 \mathbb E\big[(1-a^2)\cos^2\theta\,f''(a\sin\theta)\big]>0.
\]
For an azimuthal displacement $h$ from a bisector on the equator,
the term with $a=-\cos h$ has Hermite remainder bounded below by a
positive constant times $h^2$ on $\pi/4\le\theta\le3\pi/4$.
Indeed $f'''$ is strictly positive there and $1-\cos h\sim h^2/2$.
The mixed derivative vanishes by reflection. These two quadratic
lower bounds are uniform in the indicated $q$ interval. The remaining
terms of the mixture can only increase the difference from the minimum,
as is seen by first taking $r<1$ and then passing to the limit.

Moreover $W_\lambda$ tends uniformly
to $+\infty$ at $\Gamma$. Indeed the moment correction to $1/\ell$
is bounded below in \eqref{eq:unifmix}, since its mass is bounded
uniformly in $r$ and the integrand is bounded below by a constant
(use $m_1=0$ for $rs\le1/2$). The $1/\ell$ term equals
$2(A(r)-1)+\int_0^r(A(t)-1)\,dt/t$, where
$A(t)=\mathbb E|t\omega-Y|^{-1}$. The integral is bounded below,
and integrating along a unit length of semicircle from a nearest
point gives $A(r)\ge(3\pi)^{-1}\log(1+1/\operatorname{dist}(r\omega,\Gamma))$.
Continuity off $\Gamma$ completes the angular comparison on the
closed ball.

\subsection*{Radial comparison}
Fix $T=T_p$. Then $T\le1/2$, $\mathbb E T=0$ and
$\mathbb E T^2=1/4$. A quadratic interpolating a function $f$
with $f'''>0$ at $-1/2$ with multiplicity two and at $1/2$
is now an \emph{upper} bound, by the sign of $(T+1/2)^2(T-1/2)$.
The expectation of that quadratic is the average of its values at
$\pm1/2$. Thus with $x=r^2$,
\begin{align}
 C(r)&=\mathbb E(1-2rT+r^2)^{-3/2}\notag\\
 &\le\tfrac12\big((1+x+r)^{-3/2}+(1+x-r)^{-3/2}\big)
 \le p_*(x):=1+3x/8-2x^2+3x^3/2.\label{eq:unifp}
\end{align}
We verify the last inequality below. In particular
$\mathbb E K_r(T)\le(1-x)p_*(x)\le1-5x/8$.
Since $b_0'(r)=-\lambda r b_1(r)/3$, differentiation of the series
and \eqref{eq:unifmix} with $a_\ell=G_\ell(r)$ give
\[
 r\partial_r W_\lambda(r,p)
 \le x\frac{b_1(r)}{b_1(1)}+(1-x)C(r)-1-\frac58 x G_2(r).
\]
The bounds below show
\begin{equation}\label{eq:unifres}
 \frac{b_1(r)}{b_1(1)}-1-\tfrac58G_2(r)\le(1-x)/48 .
\end{equation}
Combining the last three estimates yields
\[
 r\partial_r W_\lambda(r,p)
 \le x(1-x)\big(19/48-2x+3x^2/2\big).
\]
Integrating from $r$ to $1$ gives
$W_\lambda(1,p)-W_\lambda(r,p)\le
(1-x)^2(36x^2-40x-1)/192$, which proves \eqref{eq:unifrad}.

\subsection*{Verification of the two bounds}
Put $A=1+x+x^2$. Squaring the middle expression of \eqref{eq:unifp}
gives $((1+x)^3+3x(1+x)+A^{3/2})/(2A^3)$.
Since $\sqrt A\le1+x/2+3x^2/8$, it suffices to check
\[
 D(x)=2p_*(x)^2 A^3-(1+x)^3-3x(1+x)-A(1+x/2+3x^2/8)\ge0 .
\]
This also shows $p_*$ cannot vanish, and $p_*(0)>0$.

For \eqref{eq:unifres} let $L=\lambda$ and put
\begin{align*}
 n_1&=L/10-L^2(1+x)/280+L^3(1+x+x^2)/15120,
 & a_1&=1-L/10+L^2/280-L^3/15120,\\
 n_2&=L/7-L^2(1+x)/168,
 & a_2&=1-L/7+L^2/168 .
\end{align*}
The alternating series for $b_1(r)$ and $h_2'(r)/(2r)$ give
\[
 \frac{b_1(r)/b_1(1)-1}{1-x}\le\frac{n_1}{a_1},
 \qquad \frac{G_2(r)}{1-x}\ge\frac{n_2}{a_2}.
\]
Indeed $h_2'(r)/(2r)=1-Lx/7+L^2x^2/168-\cdots$,
and when subtracting the value at $1$ and dividing by $1-x$
the $j$th term acquires the factor $-(1+x+\cdots+x^{j-1})$.
The magnitudes still decrease since successive such factors
have ratio at most two for $j\ge1$ and $L\le9/2$.
Both denominators and $n_2$ are positive. Hence it suffices to check
$E(x,y)=a_1a_2/48-n_1 a_2+5n_2 a_1/8\ge0$ with $L=9y/2$.
This polynomial is concave in $x$, so only $x=0,1$ need checking.

If $F(z)=\sum_i f_i z^i$ the degree-$d$
Bernstein coefficients are
$B_j=\sum_{i=0}^j f_i\binom ji/\binom di$.
Substitution gives the following exact minima.
\[
\begin{array}{c|c|c|c}
 F(z)&d&\text{indices }j&\min B_j\\ \hline
 D(z)&12&0,1&0\\
 D(z)&12&2,\ldots,12&29/2112\\
 E(0,z)&5&0,\ldots,5&1073/268800\\
 E(1,z)&5&0,\ldots,5&31/8400
\end{array}
\]
As each Bernstein basis polynomial is nonnegative on $[0,1]$,
this verifies both bounds.

\subsection*{Passage to positive thickness}
The divergence at $\Gamma$ gives a fixed small $d>0$ such that
$U<0$ on $\{x\in\overline B:\operatorname{dist}(x,\Gamma)=d\}$.
By Lemma~\ref{compact} the same holds for $U_\eps$.
Its positive nodal domain is connected and contains $0$, so it
cannot reach any opening or exterior fin without crossing this set.
By continuity, maximizers lie in the compact part of $\overline B$
at distance at least $d$ from $\Gamma$. They must therefore approach
the three limiting maximizers. At each of these points
$\partial_rU=0$ by the Neumann condition and
$\partial_r^2 U<0$ by \eqref{eq:unifrad}. The second derivative
stays strictly negative on three small closed polar neighborhoods
$1-\eta\le r\le1$, $|\omega-p|\le\eta$, and the same holds for
$U_\eps$ by $C^2$ convergence. Since its radial derivative
vanishes at $r=1$ there, $U_\eps$ is strictly increasing
along these radii up to the boundary.
On that boundary the angular Hessian of $U$ at each $p$ is negative
definite. Hence in small convex coordinate patches around these
points the boundary traces of $U_\eps$ are strictly concave.
By simplicity and positivity at zero, $U_\eps$ is invariant
under reflection across the equator and across each meridional
bisector plane. Thus the angular gradient vanishes at each $p$.
These are the only possible maximizers, and rotation symmetry gives
all three.

Finally, for $R=10$ we have $h_2'(1)\ge1.98$ and
$-b_0'(1)\le\lambda/3$. Uniform arclength gives
$m_2(\omega)=(3\omega_3^2-1)/8$. Hence
\[
 \lim_{r\downarrow0}\frac{W_\lambda(r,\omega)}{r^2}
 =\frac{\lambda}{6(-b_0'(1))}+\frac{5m_2(\omega)}{h_2'(1)}
 \ge\frac12-\frac{5}{8\cdot1.98}>0 .
\]
The Hessian at zero thus remains negative definite by Lemma~\ref{compact}.
The gradient vanishes there by the threefold rotation and reflection
across the equator, using simplicity and positivity at zero.
\end{proof}

\begin{theorem}\label{thm:uniformall}
For every fixed $R>1$ and sufficiently small $\eps>0$, no first
nonconstant Neumann eigenfunction of this constant-thickness
three-fin domain can have a global maximum at the origin.
\end{theorem}

\begin{proof}
Otherwise take a sequence $\eps\downarrow0$ and average each
eigenfunction over the group generated by rotation through $2\pi/3$
about the common axis and reflection across the equator.
The average is still a first nonconstant eigenfunction since its
value at zero is unchanged and positive, and it still has a global
maximum there. Normalize these invariant eigenfunctions as in
Lemma~\ref{shell}.

On $B$ the first positive Neumann eigenvalue in the invariant
subspace is at least $6$. Indeed degree one is absent, and the Rayleigh
quotient on each angular degree $\ell\ge2$ is at least
$\ell(\ell+1)$. In degree zero the first positive eigenvalue exceeds
$\pi^2$, since the first positive solution of $\tan z=z$ exceeds $\pi$.
On the whole domain, the Rayleigh quotient of $x_1(1-|x|^2/3)$
after subtraction of the mean gives
$\limsup\lambda_\eps\le360/83<9/2$ as the exterior volume
tends to zero. The energy lower bound in Lemma~\ref{shell},
with the invariant gap on the ball, gives
\[
 \liminf\lambda_\eps\ge\min(6,\lambda).
\]
If $\lambda\ge9/2$ we already have a contradiction. Thus along
the sequence under consideration we necessarily have
$\lambda\le360/83<9/2$. The upper bound obtained by extending $F$
by zero on $B$ gives $\limsup\leps\le\lambda$. Equality in the
lower bound now implies convergence on the fins to $-F$, up to sign,
as in Lemma~\ref{shell}.

For Lemma~\ref{compact} use the ball resolvent on the invariant
subspace. The lower bound $6$ on its spectral gap suffices for all estimates, and in
the duality argument one may take the supremum over invariant
test functions. Averaging preserves the support restriction away
from $\Gamma$, contracts the norm, and leaves the pairing unchanged
by invariance of $U_\eps$ and $\mu$. This gives the same limiting expansion with
degree one omitted, even at a degree-one resonance. Since $U(0)>0$,
the sign giving the limit $-F$ on the fins is the original sign
for all sufficiently small members of the sequence.
All estimates leading to \eqref{eq:unifrad} apply. In particular
$4\pi(U(p)-U(0))\ge1/192$. Compact convergence at $0$ and $p$
contradicts the choice of eigenfunctions.
\end{proof}

\subsection*{The second and third moments}
Both thickness profiles have the same mean, so they lead to the same
radial problem \eqref{dn}. They distribute the limiting normal flux
on the sphere differently. For an equatorial bisector $p$ and a
random point $Y$ with law $\mu$, the first two nonconstant terms
allowed by the symmetries have coefficients
\[
 m_2(p)=\tfrac34\E(\sin^2 s)-\tfrac12,\qquad
 m_3(p)=-\tfrac58\E(\sin^3 s).
\]
Indeed $p\cdot Y$ is $a\sin s$ with $a$ uniform on the list
$-1,1/2,1/2$. The cubic term is negative for both profiles.
It vanishes in the four-fin example by central symmetry.
With uniform thickness $m_2(p)=-1/8$, so both terms reduce
$U(0)-U(rp)$. The choice \eqref{w} raises $\E(\sin^2 s)$ from
$1/2$ to $3/4$, changing $m_2(p)$ to $1/16$. Thus the degree two contribution to $U(0)-U(rp)$
changes from negative to positive. Lemmas~\ref{newton3} and~\ref{gap} control the
combined effect of all degrees in every direction.

\section{The weighted disk for two fins}\label{sec:two}
In the proof of Theorem~\ref{twothm} $\Om$ is given by \eqref{slab},
$R=10$, $D=D_R$, $r=|y|$ and $s=\arg(y_1+i y_2)$.
The limiting eigenvalue problem on $D$ is
\begin{equation}\label{disk}
 -\operatorname{div}(w\nabla f)=\lambda wf\quad\text{in }D,\qquad
 \partial_\nu f=0\quad\text{on }\partial D,\qquad
 \int_D wf=0 .
\end{equation}
We choose $w$ so that a first nonconstant eigenfunction $f$ has
its maximum and minimum in $D$.
This alone does not exclude attainment of the maximum of $v_\eps$
on one of the faces $t=\pm\eps w(y)$. For this we use the additional
inequality $D^2w:D^2f<0$ at the maximum of $f$, where
$M:N=\operatorname{tr}(M^{\mathsf T}N)$.
At the minimum the sign of this inequality is reversed by symmetry.

The weight is even in both coordinates. A change in thickness near
$r=1/2$ selects the nodal diameter. A second change, close to $r=R$,
moves the extrema off $\partial D$.
Let
\[
 d=0.48,\qquad b=0.49,\qquad p(r)=\exp((11-r)^2/1000).
\]
Choose a smooth nondecreasing cutoff $\psi$ equal to zero on $[0,d]$
and one on $[b,\infty)$. Take $\chi$ smooth nondecreasing, equal to
$-1$ on $[0,2]$ and zero on $[2.05,\infty)$, with $\chi'$ supported
in $(2,2.05)$. Set
\begin{align}
 W_\alpha(r,s)&=10(1-\psi(r))+
       \psi(r)p(r)\exp(\alpha\chi(r)\cos(2s)),\label{inner}\\
 W_+(r,s)&=\tau p(r)\exp(-\beta(1+\cos(2s))).\label{outer}
\end{align}
Fix a smooth nondecreasing $\zeta$ equal to zero on $(-\infty,-1]$
and one on $[1,\infty)$. For $a=R-\delta$, let
\begin{equation}\label{smooth}
 w=(1-\zeta((r-a)/\eta))W_\alpha+
         \zeta((r-a)/\eta)W_+ .
\end{equation}
We choose the parameters in the following order: $\alpha>0$ small,
$\delta>0$ small, $\beta>0$ large, then $\tau>0$ and $\eta>0$ small.
They are fixed before letting $\eps\downarrow0$.

\section{The first positive eigenvalue on the inner disk}\label{sec:split}

Consider first \eqref{disk} with $D$ replaced by $D_a$ and
$w=W_\alpha$. All estimates in this section are uniform for
$9.5\le a\le10$.
At $\alpha=0$ write $P=W_0$. It is nonincreasing, with
$1\le P\le10$ and $P=p\le1.14$ on $[b,a]$.
Let $\lambda_0$ be the lowest eigenvalue of angular order one.
One can take the radial factor $g$ nonnegative, since replacing a
minimizer by its absolute value leaves the quotient
\[
 \frac{\int_0^a rP(g'^2+g^2/r^2)\,dr}{\int_0^a rPg^2\,dr}
\]
unchanged. Its equation is
\begin{equation}\label{g}
 (rPg')'=P(1/r-\lambda_0 r)g,\qquad
 g(0)=g'(a)=0.
\end{equation}
It follows by uniqueness for the ODE that $g>0$ on $(0,a]$ and
that the eigenvalue is simple within this radial problem: $g'(a)=0$
fixes the solution up to its value at $a$. Near zero $P=10$, so the
regular solution is a positive multiple of $r+O(r^3)$; the other
solution, of order $r^{-1}$, is excluded by square integrability.

\begin{lemma}\label{radial}
The first positive eigenvalue for $P$ is double, with eigenfunctions
$g(r)\cos s$ and $g(r)\sin s$. We have
\[
 3\le a^2\lambda_0<4.67,\qquad \lambda_0<0.052,\qquad
 g'(r)>0\quad(0<r<a).
\]
\end{lemma}
\begin{proof}
Taking $y_1$ in the variational formula gives
\[
 a^2\lambda_0\le
 a^2\frac{2\int_0^a rP\,dr}{\int_0^a r^3P\,dr}
 \le 4(1.14+10 b^2/a^2)<4.6665<4.67 .
\]
For the lower bound put $l=1/r-r/a^2$. Integration by parts gives
\begin{align*}
 \int_0^a rP(g'^2+g^2/r^2)\,dr
 &=\int_0^a rP(g'-lg)^2\,dr\\
 &\quad+\int_0^a rP
 \left(\frac4{a^2}-\frac{r^2}{a^4}-\frac{P'}P l\right)g^2\,dr.
\end{align*}
The coefficient in parentheses is at least $3/a^2$. By \eqref{g}
the flux $rPg'$ increases and then decreases, and vanishes at both
ends. This proves strict increase of $g$.

Every angular order $m\ge2$ adds at least $(m^2-1)/a^2$ to the
Rayleigh quotient for order one. For a radial function $u$ of
weighted mean zero, put $c=a/\sqrt2$. Then
\[
 \int_0^a rP u^2\,dr\le\int_0^a rP(u-u(c))^2\,dr
       \le \max(I_-,I_+)\int_0^a rP u'^2\,dr ,
\]
where $I_-$ and $I_+$ are the integrals of $rP|\log(r/c)|$ on
$(0,c)$ and $(c,a)$, respectively. For the second inequality use
\[
 |u(r)-u(c)|^2\le|\log(r/c)|
 \int_{\min(r,c)}^{\max(r,c)} tP(t)u'(t)^2\,dt
\]
and integrate separately on the two intervals. For $P=1$ both
integrals are at most $a^2/8$, so
\[
 \max(I_-,I_+)\le 1.14\,a^2/8+
 5 b^2(\log(c/b)+1/2)< a^2/5 .
\]
Thus every nonconstant radial eigenfunction has eigenvalue greater
than $5/a^2$. This proves the lemma by Fourier decomposition.
\end{proof}

\subsection*{Splitting the double eigenvalue}
Let $X$ denote the parity class odd in $y_1$ and even in $y_2$,
and $Y$ the class with the opposite parities. The two eigenvalues
are simple within these separate classes at $\alpha=0$. Their
derivatives there, with the plus sign for $X$, are
\begin{equation}\label{split}
 \lambda'_{X,Y}(0)=\pm
 \frac{\int_0^a r\psi p\,\chi\,K\,dr}{2\int_0^a rP g^2\,dr},
 \qquad K=g'^2-g^2/r^2-\lambda_0 g^2 .
\end{equation}
Indeed differentiation of the Rayleigh quotient cancels the
eigenfunction derivatives. The weight derivative is
$\psi p\chi\cos(2s)$ and the integrals of $\cos(2s)$ against
$\cos^2 s,\sin^2 s$ are $\pi/2,-\pi/2$. Smooth dependence in
each parity class follows by the implicit function theorem for the
Neumann equation with a normalization. The linearization on the
weighted orthogonal complement is invertible by the spectral gap, and elliptic
regularity gives smooth dependence in $C^2$ as well. Scaling to a
fixed disk makes these facts uniform for the indicated $a$.

\begin{lemma}\label{orientation}
The numerator in \eqref{split} is strictly negative. For all
sufficiently small fixed $\alpha>0$ the first positive eigenvalue
on $D_a$ is simple, and its eigenfunction belongs to $X$.
\end{lemma}
\begin{proof}
Put $J=rPg'$. On $0<r\le d$, $P=10$ and
$(r^3(g/r)')'=-\lambda_0 r^2 g$. Since $g$ is increasing,
\[
 \frac{dg'(d)}{g(d)}\ge 1-\lambda_0 d^2/3>0.99 .
\]
On $[d,b]$ the flux is increasing. Hence
$g(b)\le J(b)(1/9.9+\log(b/d))$ and therefore
\[
 Z=\frac{bg'(b)}{g(b)}
 \ge\frac1{1.14(1/9.9+\log(b/d))}>7 .
\]
For $b\le r\le2.05$ put
\[
 A_1=\tfrac12(g'+g/r),\qquad A_2=\tfrac12 r^2(g'-g/r).
\]
Normalize $g$ by $A_1(b)=1$. Then
$A_2(b)=b^2(Z-1)/(Z+1)>0.180075>0.18$. On this interval,
\[
 A_1'=\tfrac12\big(-(p'/p)g'-\lambda_0g\big),
 \qquad A_2'=r^2 A_1'.
\]
As $g'<2A_1$ we have $A_1'\le0.022 A_1$, so $A_1<1.04$.
Integrating $(rg)'=2rA_1$ and using $g(b)<b$ gives $g\le1.04r$.
The lower estimate $A_1'\ge-0.052\cdot1.04r/2$ now gives
\[
 A_1>0.94,\qquad
 A_2\ge0.18-0.052\cdot1.04\,r^4/8>0 .
\]
Since $K=4A_1A_2/r^2-\lambda_0g^2$, for $2\le L\le 2.05$ we get
\begin{align*}
 \int_b^L rpK\,dr
 &\ge 4\cdot0.94\left(0.18\log(2/b)
      -\frac{0.052\cdot1.04\cdot 2.05^4}{32}\right)\\
 &\quad-\frac{1.14\cdot0.052\cdot1.04^2\cdot 2.05^4}{4}
 >0.55 .
\end{align*}
On $[d,b]$, $g'\le J(b)/d\le2b\cdot1.14/d<2.4$ and
$g/r\le b/d$, so $|K|<6$. Thus
$\int_d^L r\psi p K\,dr>0.51$ throughout $[2,2.05]$.
Using $-\chi(r)=\int_r^{2.05}\chi'(L)\,dL$ for $r\le2.05$ proves
the sign in \eqref{split}. The two eigenvalue branches separate in
the asserted order, and the remaining spectrum stays separated by
Lemma~\ref{radial} and continuity.
\end{proof}

\subsection*{The maximum on the inner disk}
Write $f_-$ for the $X$ eigenfunction on $D_a$ with $f_-(a,0)=1$
in polar coordinates. For $\alpha=0$ we have $f_-=g(r)\cos s/g(a)$. Its unique maximum
is at $(a,0)$, where the radial and tangential
Cartesian second derivatives are $-(\lambda_0-a^{-2})$ and
$-a^{-2}$, with mixed derivative zero. At this point
\[
 D^2 P:D^2 f_-=-p''(a)(\lambda_0-a^{-2})-p'(a)/a^3<0,
\]
since $-p'(a)/(a p''(a))\le(11-a)/a<0.16$ and
$a^2\lambda_0\ge3$.
For sufficiently small $\alpha>0$, $f_-$ still has its unique
maximum at $(a,0)$. Indeed its gradient vanishes there by symmetry
and the Neumann condition, strict concavity persists in a small
neighborhood, and there is a strict gap elsewhere. Both inequalities
\begin{equation}\label{curvature}
 D^2 f_-<0,\qquad D^2 W_\alpha:D^2 f_-<0
\end{equation}
persist near that maximum. We fix $\alpha$ so small that the first
positive eigenvalue also remains below $1/16$. By compactness and
strict angular concavity near zero, for a constant $0<D_0<1/2$
independent of $a$,
\begin{equation}\label{twotrace}
 f_-(a,s)\le1-D_0(1-\cos(2s)).
\end{equation}
For instance $\cos s\le1-(1-\cos(2s))/4$ and the estimate with
smaller $D_0$ persists by $C^2$ convergence and evenness in $s$.

\section{Displacement of the extrema into the disk}\label{sec:collar}
Fix $0<\delta<1/2$ with $\delta^2<D_0/24$ and set $a=R-\delta$.
First let $w_\tau$ equal $W_\alpha$ on $D_a$ and $W_+$ on
$C=\{a<r<R\}$. At $r=a$ the trace and the weighted radial
derivative of an eigenfunction are continuous. We will obtain an
upper bound in $C$ which is attained at $(a,0)$ and has strictly
negative radial derivative there. Continuity of the weighted
derivative will then give a strictly larger value in $D_a$.

\subsection*{A supersolution on $C$}
Write $\rho=(r-a)/\delta$, $\xi=\cos(2s)$ and put
\begin{align*}
 \Phi(\rho)&=1-\rho/2+(2\rho-1)_+^3/12,\qquad
 k(\rho)=(800/\delta^2)(2\rho-\rho^2),\\
 h(\rho,\xi)&=\tfrac12(1+\xi)\exp\big(-k(\rho)(1-\xi)\big),\\
 \mathcal B(r,s)&=1-D_0+2\delta^2(2\rho-\rho^2)+D_0\Phi(\rho)h(\rho,\xi).
\end{align*}
Since $1-\Phi(\rho)\ge5\rho/12$, $0\le h\le1$ and
$\delta^2<D_0/24$, we have
\begin{equation}\label{eq:annulusbarrier}
 \mathcal B(a,s)=1-\tfrac{D_0}2(1-\xi),\qquad
 0<\mathcal B(r,s)\le1-\tfrac{D_0}4\rho,\qquad
 \partial_r\mathcal B(R,s)=0 .
\end{equation}
We claim that for sufficiently large $\beta$ and all
$\lambda\in[0,1/16]$,
\[
 -W_+^{-1}\operatorname{div}(W_+\nabla\mathcal B)-\lambda\mathcal B>0.
\]
In the variables $r,\xi$ the left hand side equals
\[
 -\mathcal B_{rr}-\Big(\frac1r+\frac{p'}p\Big)\mathcal B_r
 -\lambda\mathcal B
 +\frac4{r^2}\big(\xi\mathcal B_\xi-(1-\xi^2)\mathcal B_{\xi\xi}
                      +\beta(1-\xi^2)\mathcal B_\xi\big).
\]
Omit the term involving $\beta$ for the moment. The contribution
of the first two terms applied to $1-D_0+2\delta^2(2\rho-\rho^2)$,
together with $-\lambda\mathcal B$, exceeds $3$, since
$0<1/r+p'/p<1/8$. At $\xi=-1$ the remaining radial terms vanish
and the angular term is at least $-2D_0/r^2$.
At $\xi=1$ we have $h=1$ and $h_\xi=1/2+k$. The term involving
$\Phi'$ is nonnegative. For $\rho\le1/2$, $\Phi''=0$; for $\rho\ge1/2$,
\[
 \frac{4\Phi(\rho)(1/2+k(\rho))}{r^2}
 \ge\frac{12}{\delta^2}>\frac{\Phi''(\rho)}{\delta^2},
\]
by $\Phi\ge1/2$, $k\ge600/\delta^2$ and $\Phi''\le2$ there.
Thus the expression without $\beta$ is positive in neighborhoods of
both endpoints, uniformly in $\rho$ and $\lambda$. On the remainder
of the rectangle $(1-\xi^2)\mathcal B_\xi$ has a positive lower bound.
This proves the claim. For the particular $\delta,\beta$ used in
Fig.~\ref{fig:two}, a different comparison is given in
Appendix~\ref{app:parameters}.

\subsection*{The limit as $\tau\downarrow0$}
With $\beta$ fixed as above, let $\lambda_\tau$ be the first positive
eigenvalue with weight $w_\tau$, and $F_\tau$ a corresponding
eigenfunction of weighted squared norm one and weighted mean zero.
Write $\lambda_-$ for the first positive eigenvalue on $D_a$.
Extend $f_-$ to $C$ by $f_-(r,s)=f_-(a,s)$. The extension is
odd in $y_1$, and the contributions of $C$ to the numerator and
denominator of its Rayleigh quotient are $O(\tau)$. Hence
$\limsup_{\tau\downarrow0}\lambda_\tau\le\lambda_-<1/16$.

The restrictions of $F_\tau$ to $D_a$ are bounded in $H^1$, so their
traces at $a$ are bounded in $L^2$. On each radial interval use
$|F_\tau(r,s)|^2\le 2|F_\tau(a,s)|^2+
2\delta\int_a^R|\partial_r F_\tau(u,s)|^2\,du$. The ratio of the
extreme values of $rp(r)$ in the collar is less than two. Consequently
\begin{equation}\label{mass}
 \int_C w_\tau F_\tau^2\le O(\tau)+
               4\delta^2\int_C w_\tau|\partial_r F_\tau|^2 .
\end{equation}
The weighted integral of $F_\tau$ on $C$ is $O(\sqrt\tau)$ by Cauchy's
inequality. Thus its weighted mean on the inner disk tends to zero.
If the collar mass tends to $m$ along a subsequence, the variational
bound on $D_a$ and \eqref{mass} imply
\[
 \lambda_-\ge\liminf\lambda_\tau\ge
       \lambda_-(1-m)+m/(4\delta^2)
\]
along that subsequence. Hence $m=0$. Compactness gives convergence
on $D_a$ in $L^2$, up to sign, to the normalized $f_-$.
Two orthonormal eigenfunctions would have orthogonal limits,
contrary to simplicity on $D_a$. Thus $\lambda_\tau$ is simple for
small $\tau$, and the signs of $F_\tau$ under the two reflections
are those of $f_-$ by convergence.

In fact, convergence holds in $C^2(\overline D_a)$, with derivatives
at $a$ taken from the left. Write
$\|u\|_{1,\tau}^2=\int_D w_\tau(u^2+|\nabla u|^2)$. For every $j\ge0$,
\[
 |\partial_s^j w_\tau|\le C_j w_\tau,\qquad
 \|\partial_s^j F_\tau\|_{1,\tau}\le C'_j
\]
with constants independent of $\tau$. To see the second bound, write
$F_j=\partial_s^jF_\tau$. Differentiating the weak equation by rotation
gives
\begin{align*}
 \int_D w_\tau(\nabla F_j\cdot\nabla u-\lambda_\tau F_j u)
 =-\sum_{i=1}^j\binom ji\int_D (\partial_s^i w_\tau)
 (\nabla F_{j-i}\cdot\nabla u-\lambda_\tau F_{j-i}u).
\end{align*}
For $j\ge1$, $\int_D w_\tau F_j^2\le R^2\|F_{j-1}\|_{1,\tau}^2$.
Taking $u=F_j$ and applying Cauchy's inequality now gives the bound
by induction. To justify the differentiation, take angular difference
quotients of the equation for $F_{j-1}$. Rotations preserve the two
disks and $w_\tau(r,s+h)/w_\tau(r,s)$ is uniformly bounded. Thus the
same estimates hold for the difference quotients, and weak compactness
gives the asserted derivatives and equation.

For $a-1<r<a$ use
\[
 (F_\tau)_{rr}=-
 (1/r+\partial_r\log w_\tau)(F_\tau)_r
 -r^{-2}\big((F_\tau)_{ss}+(\partial_s\log w_\tau)(F_\tau)_s\big)
 -\lambda_\tau F_\tau .
\]
Iteration bounds all Sobolev norms up to the interface from inside.
Ordinary interior estimates cover the rest of $D_a$, including zero.
This proves the claimed convergence by compactness. The same argument
on the other side for fixed $\tau$ justifies pointwise flux matching.

\subsection*{Comparison and smoothing}
Renormalize $F_\tau$ by $F_\tau(a,0)=1$. For sufficiently small
$\tau$, $F_\tau(a,s)\le\mathcal B(a,s)$ by \eqref{twotrace}
and \eqref{eq:annulusbarrier}. Indeed, near $s=0$, evenness and
$C^2$ convergence give
$|F_\tau(a,s)-f_-(a,s)|\le o(1)s^2$, whereas the difference
$\mathcal B(a,s)-f_-(a,s)$ is at least $D_0\sin^2 s$. At $s=\pi$
we have $F_\tau(a,\pi)=-1$, and on the remaining compact set the
limiting inequality is strict.

Let $u=(F_\tau-\mathcal B)_+$ on $C$. It vanishes at $r=a$. Using
$u$ as a test function in the difference of the two weak inequalities
and applying \eqref{mass} with zero trace term gives
\[
 \int_C w_\tau|\nabla u|^2
 \le\lambda_\tau\int_C w_\tau u^2
 \le4\delta^2\lambda_\tau\int_C w_\tau|\nabla u|^2.
\]
Thus $F_\tau\le\mathcal B$ on $C$. Equality at $(a,0)$ and
\eqref{eq:annulusbarrier} imply
\[
 \partial_r F_\tau(a+,0)\le-D_0/(4\delta)<0,\qquad
 \partial_r F_\tau(a-,0)=\tau e^{-2\beta}\partial_r F_\tau(a+,0)<0.
\]
Here the last identity uses continuity of $w_\tau\partial_r F_\tau$
at $a$. Hence $F_\tau>1$ at some point of $D_a$, so all maximizers
lie in $D_a$. By convergence to $f_-$ they lie in an arbitrarily
small neighborhood of $(a,0)$ for sufficiently small $\tau$.
Strict concavity gives uniqueness, and both inequalities
in \eqref{curvature} persist at the maximum. Oddness in $y_1$
gives a unique minimum on the opposite ray.

Fix such a $\tau$ and smooth the jump as in \eqref{smooth}. At this
stage the weights are uniformly bounded above and below by positive
constants as $\eta\downarrow0$. The Rayleigh quotient of $F_\tau$, of mean zero by oddness also
for the smoothed weights, gives the upper bound $\lambda_\tau+o(1)$
for the first positive eigenvalue. The normalized eigenfunctions
are bounded in $H^1(D)$. For any subsequence converging weakly in
$H^1(D)$ and strongly in $L^2(D)$, normalization and mean zero pass
to the limit. So does the weak equation, since for each fixed
test function $u$ we have $w\nabla u\to w_\tau\nabla u$ in $L^2$
by dominated convergence. Hence the first positive eigenvalue
converges to $\lambda_\tau$, and the eigenfunctions, up to sign and
normalization, to $F_\tau$. Simplicity and the two symmetries follow as above.

The convergence is uniform on $\overline D$. The angular estimates
above hold uniformly through the smoothing layer. In polar coordinates
near the layer we have boundedness in $H^1_r H^1_s$ and hence
compactness in $C^0$ by the one-dimensional Sobolev inequalities in
both variables. Away from the layer the coefficients are fixed and
ordinary interior and Neumann estimates give $C^2$ convergence.
In particular this holds in small neighborhoods of the two extrema,
which have positive distance from the jump at the fixed $\tau$.
Thus for sufficiently small fixed $\eta$, the first mode $f$ of
\eqref{disk} has just one maximum and one minimum, both interior,
and at the maximum
\begin{equation}\label{sign}
 D^2 f<0,\qquad D^2w:D^2 f<0 .
\end{equation}
The maximum lies on the positive $y_1$-axis at radius greater than
one, by reflection symmetry and its location near $(a,0)$.

\section{From the disk to the three-dimensional slab}\label{sec:3d}
Throughout this section $w$ is any fixed smooth
positive weight on $\overline D$ and the first positive eigenvalue
$\lambda$ in \eqref{disk} is simple. Let $f$ be its eigenfunction with
$\int_D wf^2=1$.

\subsection*{Convergence of the first mode}
Write $\leps$ for the first positive Neumann eigenvalue on $\Om$ and
normalize $v_\eps$ by $\int_{\Om} v_\eps^2=2\eps$.
A smooth parametrization from $D\times(-1,1)$ is given implicitly by
\[
 X_\eps(u,z)=(y,t),\qquad
 y=\sqrt{1-t^2/R^2}\,u,\qquad t=\eps z w(y).
\]
After substitution, the derivative of the right hand side in the
equation for $t$ is $O(\eps^2)$ on $|t|\le\eps\max w$. The inverse
is $(y,t)\mapsto(y/\sqrt{1-t^2/R^2},t/(\eps w(y)))$. Thus $X_\eps$
is a diffeomorphism up to the boundary, and
\[
 |\det DX_\eps|=\eps(w(u)+O(\eps^2)),\quad
 \partial_{u_i}X_\eps=(e_i,0)+O(\eps),\qquad
 \partial_z X_\eps=O(\eps).
\]
Here $e_i$ is a coordinate vector in the plane. In particular,
$\Om$ is a Lipschitz domain.

Using $f(y)$ minus its average over $\Om$ in the Rayleigh quotient and making
this change of variables gives $\limsup_{\eps\downarrow0}\leps\le\lambda$.
Write $V_\eps=v_\eps\circ X_\eps$. On the fixed cylinder,
\[
 \|\nabla_u V_\eps-(\nabla_y v_\eps)\circ X_\eps\|_2+
 \|\partial_z V_\eps\|_2
 \le C\eps\|(\nabla v_\eps)\circ X_\eps\|_2=O(\eps),
\]
since $\int_{\Om}|\nabla v_\eps|^2=2\eps\leps$. Thus $V_\eps$ is
bounded in $H^1$, and every subsequential weak $H^1$, strong $L^2$
limit is a function $V(u)$ with $\int_D wV^2=1$, $\int_D wV=0$.
Along the subsequence,
\[
 \liminf\leps\ge
 \liminf\frac12\int_{D\times(-1,1)}w(u)|\nabla_u V_\eps|^2\,du\,dz
 \ge\int_D w|\nabla V|^2\ge\lambda .
\]
Thus $\leps\to\lambda$ and $V=\pm f$.
Choose the sign so that $\int_{\Om}v_\eps f(y)\,dx>0$.
It follows that $V_\eps\to f$ in $L^2$ without passing to subsequences.
Two orthogonal eigenfunctions would yield orthogonal limits, so
$\leps$ is simple for small $\eps$. Reflection in $t$ preserves
$v_\eps$, since the limit is nonzero and independent of $z$.
For any reflection of the disk preserving $w$, the parity of
$v_\eps$ agrees with that of $f$.

Set $dm=dx/\eps$ on $\Om$. By the change of variables,
$\int_{\Om}|v_\eps-f(y)|^2\,dm\to0$. The Sobolev inequality
on $D\times(-1,1)$ and the bounds on $DX_\eps$ give
\[
 \|u\|_{L^6(dm)}^2\le C\int_{\Om}(|\nabla u|^2+u^2)\,dm .
\]
For $\sigma=\pm1$ put $h=\sigma(v_\eps-f(y))$ and
$T=(h-k)_+$, $0<k<1$. Use $\sigma T$ as a test function in the
Neumann equation. With $A_k=\{h>k\}$ we have
\begin{align*}
 \int_{\Om}|\nabla T|^2\,dm
 &=\leps\int_{A_k} (T+k+\sigma f)T\,dm
 -\sigma\int_{A_k}\nabla f\cdot\nabla T\,dm\\
 &\le \tfrac12\int_{\Om}|\nabla T|^2\,dm+
 C\Big(\int_{\Om}T^2\,dm+m(A_k)\Big).
\end{align*}
Since $\int T^2\,dm\le m(A_k)^{2/3}\|T\|_{L^6(dm)}^2$, the
Sobolev inequality yields $\|T\|_{L^6(dm)}^2\le C m(A_k)$ when
$m(A_k)$ is sufficiently small. For such $k$, by H\"older's inequality,
\[
 H(k)=\int_{\Om} T\,dm\le C m(A_k)^{4/3}
   =C(-H'(k))^{4/3}\quad\text{for a.e. }k .
\]
Fix $l\in(0,1)$. On $[l/2,l]$ we have
$m(A_k)\le4l^{-2}\int_{\Om}h^2\,dm\to0$. If $H(l)>0$ then
$-(H^{1/4})'\ge c>0$ a.e. there, so $H(l/2)^{1/4}\ge cl/2$.
But $H(l/2)\le 2l^{-1}\|h\|_{L^2(dm)}^2\to0$.
Hence $\max_{\overline\Om}|v_\eps-f|\le l$ for small $\eps$,
using continuity on each fixed Lipschitz domain \cite{Nittka}.

\subsection*{The maximum in the transverse direction}
Only the equation and the two boundary conditions near an interior
maximum of $f$ are needed in this argument.

\begin{lemma}\label{disk:local}
Let $U$ be a disk about $p$, $w>0$ smooth in $U$, and
$\leps\to\lambda$. Suppose that $v_\eps$ is even in $t$, satisfies
$-\Delta v_\eps=\leps v_\eps$ for $y\in U$, $|t|<\eps w(y)$,
and has zero normal derivative on the two faces $t=\pm\eps w(y)$.
Suppose that $v_\eps(y,\eps w(y)z)\to f(y)$ uniformly on
compact subsets of $U\times[-1,1]$, where
$-\operatorname{div}(w\nabla f)=\lambda wf$ in $U$.
If $\nabla f(p)=0$ and \eqref{sign} holds at $p$, there is a closed
disk $K\subset U$ about $p$ such that, for all sufficiently small
$\eps$, the maximum of $v_\eps$ on
$\{(y,t):y\in K,\ |t|\le\eps w(y)\}$ is attained at a unique point
$(Q_\eps,0)$, where $Q_\eps\to p$ and $D^2v_\eps(Q_\eps,0)<0$.
\end{lemma}

\begin{proof}
For $y\in U$ put
\[
 u(y,z)=v_\eps(y,\eps w(y)z),\quad |z|\le1,\qquad
 b=\nabla\log w,\qquad D_i=\partial_{y_i}-z b_i\partial_z
 \quad(i=1,2).
\]
Thus $D_i u(y,z)=(\partial_{y_i}v_\eps)(y,\eps w(y)z)$.
For each closed disk $K\subset U$ we claim that $u\to f$ in
$C^j(K\times[-1,1])$ for every $j$.

Up to a common factor $\eps$, the mass and energy densities in
these coordinates are
\[
 wu^2,\qquad w\Big(\sum_i|D_i u|^2+\frac{|u_z|^2}{\eps^2 w^2}\Big).
\]
The form is uniformly elliptic and bounded in
$(\nabla_y u,\eps^{-1}u_z)$, with uniformly bounded coefficient
derivatives in $y$ of all orders. Thus on smaller disks
\[
 \|\partial_y^\alpha u\|_2+
 \|\nabla_y\partial_y^\alpha u\|_2+
 \eps^{-1}\|\partial_z\partial_y^\alpha u\|_2\le C_\alpha
\]
for every multi-index $\alpha$. Indeed, for $\alpha=0$ use
$u\varphi^2$ as a test function with $\varphi\in C_c^\infty(U)$.
For derivatives of order $j+1$, take a horizontal difference quotient
of the equation differentiated $j$ times in $y$. Use the same
quotient of the differentiated solution times $\varphi^2$ as a test
function. Its $L^2$ norm is bounded by the preceding horizontal
gradient estimate. The terms containing derivatives of the coefficients
are bounded by a constant times the energy norm of the test function
by the estimates of orders at most $j$. Cauchy's inequality and
passage to the limit give the assertion by induction on nested disks.
No cutoff at $z=\pm1$ is needed because of the Neumann conditions.

For higher $z$ derivatives use the equation
\[
 (1+\eps^2 w^2 z^2|b|^2)u_{zz}
 =-\eps^2 w^2\left(\Delta_y u-2z b\cdot\nabla_y u_z
     +z(|b|^2-\operatorname{div} b)u_z+\leps u\right).
\]
Successive differentiation bounds all derivatives in $L^2$.
Sobolev compactness and the known uniform limit give the claim.
In particular, even derivatives in the \emph{physical} variable $t$
satisfy
\begin{equation}\label{eq:lifteven}
 (\partial_t^{2j}v_\eps)(y,\eps w z)
 =\left(-\sum_i D_i^2-\leps\right)^j u
 \longrightarrow (-\Delta_y-\lambda)^j f
\end{equation}
in $C^k(K\times[-1,1])$ for every $k$. Here we used that
$\partial_t^2 v_\eps=(-\Delta_y-\leps)v_\eps$ at fixed $t$ and
that these operators commute.

Let $F_\eps,G_\eps,J_\eps$ be the restrictions to $t=0$ of
$v_\eps,\partial_t^2v_\eps,\partial_t^4v_\eps$, respectively. By
\eqref{eq:lifteven} their smooth limits are
\[
 f,\qquad G=(-\Delta_y-\lambda)f=b\cdot\nabla f,\qquad
 J=(-\Delta_y-\lambda)G.
\]
Choose a small closed disk $K\subset U$ centered at $p$ on which
$D^2 f<0$. Since $F_\eps\to f$ in $C^2(K)$, for small $\eps$
there is a unique maximizer $Q_\eps$ of $F_\eps$ on $K$,
$Q_\eps\to p$ and $\nabla F_\eps(Q_\eps)=0$.
Abbreviate
\[
 M=D^2 f(p),\quad H=w(p),\quad a=b(p),\quad
 T=D^2w(p):M.
\]
At $p$ one has $\nabla G=M a$ and
\begin{equation}\label{eq:liftJ}
 J(p)=-2Db(p):M+a^T M a=-2T/H+3a^T M a.
\end{equation}
Indeed $\nabla\Delta f(p)=-\nabla G(p)$, and
$Db(p)=D^2 w(p)/H-aa^T$.

The upper face condition is
$\partial_t v_\eps=\eps\nabla w\cdot\nabla_y v_\eps$ at
$t=\eps w(y)$. Expand at $y=Q_\eps$ in the vertical variable,
using evenness, $\nabla F_\eps(Q_\eps)=0$ and \eqref{eq:lifteven}.
Dividing by $\eps w$ gives, with the right side evaluated at $Q_\eps$,
\begin{align}
 G_\eps(Q_\eps)
 &=\eps^2\left(\frac{w}{2}\nabla w\cdot\nabla G_\eps
                     -\frac{w^2}{6}J_\eps\right)+O(\eps^4)
   =\eps^2\frac{H T}{3}+o(\eps^2).
 \label{eq:liftG}
\end{align}
The last equality uses \eqref{eq:liftJ}. The Taylor remainders are
uniform by the bounds for the sixth vertical derivative and for the
horizontal derivatives of the fourth vertical derivative.

Suppose that $y\in K$, $0<|t|\le\eps w(y)$ and
$v_\eps(y,t)\ge v_\eps(Q_\eps,0)$ along a sequence $\eps\downarrow0$.
Then $y\to p$ by uniform convergence.
Write $d=y-Q_\eps$. The expansion
\[
 v_\eps(y,t)=F_\eps(y)+\tfrac12 t^2G_\eps(y)
              +\tfrac1{24}t^4J_\eps(y)+O(t^6)
\]
and strict concavity give
$c|d|^2\le C t^2(\eps^2+|d|)+C t^4$ by \eqref{eq:liftG}.
Hence $|d|=O(\eps |t|)$. Taylor expansion of the three planar
functions and completion of the square now give
\begin{align*}
 v_\eps(y,t)-v_\eps(Q_\eps,0)
 &=\tfrac12 d^T M d+\tfrac12 t^2 a^T M d
     +\frac{\eps^2 t^2 H T}{6}
     +\frac{t^4}{24}J(p)+o(\eps^2 t^2)\\
 &=\tfrac12(d+\tfrac12 t^2 a)^T M(d+\tfrac12 t^2 a)
    +\frac{T}{12H}t^2(2\eps^2 H^2-t^2)+o(\eps^2 t^2).
\end{align*}
The first term is nonpositive, and
$t^2\le\eps^2(H^2+o(1))$. Since $T<0$, the right side is strictly
negative, a contradiction. At $(Q_\eps,0)$ the mixed horizontal
and vertical entries of the Hessian vanish by evenness, its
horizontal block is negative definite, and its vertical entry is
negative by \eqref{eq:liftG}.
\end{proof}

Apply Lemma~\ref{disk:local} at the unique maximum of $f$
constructed in Section~\ref{sec:collar}. Uniform convergence on the
whole slab places every maximizer over $K$ for small $\eps$. Thus
there is a unique maximum. It lies on the $y_1$-axis by evenness in
$y_2$, at distance greater than one from the origin. Oddness in $y_1$
gives a unique minimum at the opposite point. Both are nondegenerate.
Boundary values of both signs occur on the faces over fixed interior
points of $D$ where $f$ has opposite signs, again by uniform convergence.

Since $v_\eps$ vanishes on $y_1=0$, Courant's nodal domain theorem
\cite{CourantHilbert} implies that each of the two open halves of
$\Om$ contains just one nodal domain. Thus $v_\eps\ge0$ on $y_1>0$ and
$v_\eps\le0$ on $y_1<0$ in $\Om$. Each half is connected, since its vertical segments
meet the middle half-disk. The strong maximum principle excludes
interior zeros there, proving the nodal set assertion of
Theorem~\ref{twothm}.

\section{Geometry of the slab and the no-bottleneck condition}\label{sec:nb}
For sufficiently small $\alpha>0$,
\[
 \partial_r\log\big(p(r)\exp(\alpha\chi(r)\cos(2s))\big)
 \le-2(11-R)/1000+\alpha\|\chi'\|_\infty<0 .
\]
In \eqref{inner} the term with $\psi'$ is nonpositive since
$p(r)\exp(\alpha\chi(r)\cos(2s))<10$. Likewise, in \eqref{smooth}
the term with $\zeta'$ is nonpositive since $W_+\le W_\alpha$ for
small $\tau$. Thus $w$ is nonincreasing on rays and $\Om$ is starlike.

In fact for some $c_*>0$ depending on the fixed profile,
\begin{equation}\label{strength}
 -y\cdot\nabla w(y)\ge c_*|\nabla w(y)|^2 .
\end{equation}
For $r\ge b$ this follows by strict decrease and compactness. On
$[d,b]$, $-w_r\ge c\psi$ and $|w_s|\le C\psi$, while $w_r$ is
bounded. These inequalities imply \eqref{strength} since $d>0$.
On $r\le d$ the weight is constant.

Take $x=(y,t)\in\Om$ with $t\ge0$, and choose a nearest complement
point $P$ with $P_3\ge0$ by reflection. If $|P|=R$, it is a nearest
point on the sphere, so $(P-x)\cdot x\ge0$. Otherwise
$P=(u,\eps w(u))$ lies on a smooth face and
\[
 P-x=l(-\eps\nabla w(u),1),\qquad 0\le l\le\eps w(u).
\]
Consequently
\[
 (P-x)\cdot x\ \ge\
 l\eps\big(-u\cdot\nabla w(u)-\eps^2 w(u)|\nabla w(u)|^2\big)
 \ \ge\ 0
\]
for $\eps^2\max w\le c_*$ by \eqref{strength}. Along any unit ray
$\xi$, the distance
function $d_\xi(h)=\dist(h\xi,\Om^c)$ is Lipschitz. At differentiability
points with $x=h\xi\in\Om$, $h>0$, contact from above with the distance
to $P$ gives $d_\xi'(h)=(x-P)\cdot\xi/d_\xi(h)\le0$. This proves
\eqref{nb}.

On a sphere of radius $0<L<R$ in the upper hemisphere, the
complement is given by
\[
 t-\eps w(\sqrt{L^2-t^2}\,e_s)\ge0,\qquad e_s=(\cos s,\sin s).
\]
At fixed $s$ the left side is strictly increasing for small $\eps$,
since $|w_r|/r$ is bounded. Thus the complement there is empty or
connected to the north pole by meridians. The lower hemisphere gives
the other cap. For $L\ge R$ the entire sphere is in the complement.
This completes the proof of Theorem~\ref{twothm}.

\section{Two fins with and without the ball}\label{sec:any}

Write $\Om(w)$ for the slab \eqref{slab} and let
$A_b=\{y:1<|y|<b\}$. Consider the problem
\begin{equation}\label{mixed}
 -\operatorname{div}(w\nabla g)=\nu wg\quad\hbox{in }A_R,\qquad
 g|_{r=1}=0,\qquad g_r|_{r=R}=0 .
\end{equation}
We take the lowest eigenvalue and the positive eigenfunction in
\eqref{mixed}. Thus no orthogonality condition is imposed.

\begin{proposition}\label{prop:common}
The profile $w$ in Theorem~\ref{twothm} can be chosen so that for
all sufficiently small $\eps>0$ the first positive Neumann eigenvalue
of $B\cup\Om(w)$ is simple. A corresponding eigenfunction has
precisely two global maxima, both nondegenerate, at interior points
$(\pm b_\eps,0,0)$, $1<b_\eps<R$.
\end{proposition}

\begin{proof}
We first choose the parameters in \eqref{smooth} so that $\nu<1/16$
and $g$ has exactly two maxima, both interior, on the $y_1$-axis,
with \eqref{sign} holding at both points, with $g$ in place of $f$.

Consider \eqref{mixed} on $A_a$, $9.5\le a\le10$, with outer
condition at $a$ and weight $W_\alpha$. For $\alpha=0$ the positive
eigenfunction $g_0$ is radial by simplicity. Normalize it by $g_0(a)=1$
and write $\nu_0$ for its eigenvalue. The Rayleigh quotient of
$\log r$ gives
\[
 \nu_0\le\frac{e^{1/10}\log 10}{\int_1^9 r(\log r)^2\,dr}<\frac1{32}.
\]
Since $(rp g_0')'=-\nu_0 rp g_0$ and $g_0'(a)=0$, we have
$g_0'>0$ on $[1,a)$ and $g_0''(a)=-\nu_0$.

Normalize $g_\alpha$ to have average one on $r=a$. Then
\begin{equation}\label{annsplit}
 g_\alpha(r,s)=g_0(r)+\alpha G(r)\cos(2s)+O(\alpha^2)
 \quad\hbox{in }C^2(\overline A_a).
\end{equation}
Indeed, after an affine change of radial variable to a fixed interval,
the implicit function theorem for a simple eigenpair and elliptic
regularity give smooth dependence on $\alpha,a$. Rotation through
$\pi/2$ changes $\alpha$ to $-\alpha$, so the first derivative of
the eigenvalue vanishes at zero. Differentiating the equation gives
\[
 -(rpG')'+rp(4/r^2-\nu_0)G=rp\chi'g_0',
 \qquad G(1)=G'(a)=0.
\]
The right hand side is nonnegative and not identically zero. Since
$4/r^2-\nu_0>0$, the maximum principle and the boundary point lemma
give $G(a)>0$, uniformly in $a$.

For small $\alpha>0$, $\partial_r g_\alpha>0$ on $1\le r<a$,
by the strict inequality for $g_0'$ away from $a$ and strict radial
concavity near $a$. On $r=a$ the only maxima are at $s=0,\pi$, by
\eqref{annsplit} and reflection symmetry. At either point the Hessian
is diagonal in radial and tangential coordinates, with entries
$-\nu_0+O(\alpha)$ and $-4\alpha G(a)/a^2+O(\alpha^2)$. Also
\[
 D^2 W_\alpha:D^2 g_\alpha=-p''(a)\nu_0+O(\alpha)<0 .
\]
After division by $g_\alpha(a,0)$ the trace satisfies \eqref{twotrace}
with $D_0=c\alpha$ for some $c>0$ independent of $a$. In fact the
remainder in the difference of the two traces at $s$ and at zero
is $O(\alpha^2(1-\cos(2s)))$, by evenness and $\pi$-periodicity.

Use this smaller $D_0$ also for the disk. In particular we take
$\delta^2<c\alpha/24$; the choice $\delta=0.08$ in
Fig.~\ref{fig:two} concerns the slab alone. Choose $\beta$ as in
Section~\ref{sec:collar}. With the discontinuous weight
$w_\tau$, extension by the trace at $a$ gives the upper bound
$\nu_\alpha+O(\tau)$, where $\nu_\alpha$ is the eigenvalue on $A_a$.
If $m$ is a subsequential limit of the fraction of mass in $C$,
\eqref{mass} gives
\[
 \nu_\alpha\ge \nu_\alpha(1-m)+m/(4\delta^2).
\]
Thus $m=0$. The limit on $A_a$ is $g_\alpha$, up to normalization.
The estimates for the angular derivatives apply since rotations
preserve the zero trace at $r=1$. They give $C^2$ convergence on
$\overline A_a$ from the inside. Normalize the value at $(a,0)$ to
one. By symmetry and $C^2$ convergence, the difference of the normalized
traces is $o(1)\dist(s,\pi\mathbb Z)^2$. Thus \eqref{twotrace}
gives the trace bound in \eqref{eq:annulusbarrier} for small $\tau$.
Consequently the eigenfunction is bounded above by $\mathcal B$
in $C$ and has strictly negative outer radial derivative at both
points of contact. Continuity of $w_\tau\partial_r g$ gives a strictly
negative derivative from the inside at each point. As in
Section~\ref{sec:collar}, strict concavity near these points, the
strict gap elsewhere on $\overline A_a$, and symmetry give exactly
two equal maxima in $A_a$. Both satisfy \eqref{sign}. For fixed
$\tau$ the smoothing argument there applies in the subspace of
functions vanishing on $r=1$, with no need to subtract a mean.
This proves the assertions about \eqref{mixed}. The choices of
$\tau$ and then $\eta$ can be made simultaneously for the disk
and annulus.

We next show that \eqref{mixed} gives the limit on adding $B$.
This part of the proof applies to any fixed smooth positive $w$,
even in both variables and nonincreasing on rays, with the stated
properties of $\nu$ and $g$. Normalize $\int_{A_R}wg^2=1$.
The union is Lipschitz: at a point on a face $t=\pm\eps w(y)$
the scalar product of $(y,t)$ with the outward normal is positive,
since $w-y\cdot\nabla w>0$. The same is true on the two spheres.
At an intersection the surfaces are locally graphs in a common
direction and the boundary is their maximum or minimum.

In the part exterior to $B$ use coordinates $(r,s,z)$,
$1<r<R$, $|z|<1$, given by
\[
 x=(l e_s,\eps z w(l e_s)),\qquad
 e_s=(\cos s,\sin s),\qquad l^2+\eps^2 z^2w(l e_s)^2=r^2 .
\]
Here $r=|x|$, $l=r+O(\eps^2)$ in $C^1$, and the Jacobian is
$\eps r(w(r e_s)+O(\eps^2))$. Let $\widetilde g(x)=g(r,s)$ in
this part and zero in $B$. The zero trace at $r=1$ makes this
a Lipschitz function with a bound independent of $\eps$.
Its mean is $O(\eps)$. Its Rayleigh quotient after subtraction of
the mean is $\nu+o(1)$.

Let $u_\eps$ be a first nonconstant eigenfunction on the union,
$\int u_\eps^2=2\eps$. We have
\[
 \left|\int_B u_\eps\right|=O(\eps),\qquad
 \|u_\eps\|_{H^1(B)}=O(\sqrt\eps),\qquad
 \int_{\partial B\cap\Om(w)}u_\eps^2\,d\sigma=O(\eps^{3/2}),
\]
the last bound by the $L^4$ trace inequality and the $O(\eps)$
area of the opening. In the above coordinates the functions are
bounded in $H^1$, and their $z$ derivatives are $O(\eps)$ in $L^2$.
Pass to a subsequence converging weakly in $H^1$ and strongly in
$L^2$ to $v(r,s)$. The trace bound gives $v(1,s)=0$. If
$m=\lim(2\eps)^{-1}\int_B u_\eps^2$, then $\int_{A_R}wv^2=1-m$ and
\[
 \nu\ge\liminf\frac{1}{2\eps}\int_{B\cup\Om(w)}|\nabla u_\eps|^2
 \ge \lambda_B m+\int_{A_R}w|\nabla v|^2
 \ge \lambda_B m+\nu(1-m).
\]
For the middle inequality, the metric on the surfaces $z=$ constant
is $\operatorname{diag}(1,r^2)+O(\eps^2)$ in $(r,s)$, and we
discard the derivative normal to these surfaces. Since
$\lambda_B>\nu$, we have $m=0$ and $v=\pm g$. Orthogonality excludes
multiplicity for small $\eps$. Choose the positive sign in the limit.
The eigenfunction is even in each variable by simplicity and convergence.

Finally $u_\eps-\widetilde g\to0$ in $L^2(dx/\eps)$ on the union.
The Sobolev inequality of Section~\ref{sec:3d} holds for this measure:
use the fixed product in the above coordinates on the exterior and
the ordinary inequality on $B$ (its squared-norm constant acquires
a factor $\eps^{2/3}$). The level set argument there applies to
$h=\pm(u_\eps-\widetilde g)$ since $\widetilde g$ and its gradient
are uniformly bounded. In particular,
$\int(h-k)_+\,dx/\eps\le k^{-1}\int h^2\,dx/\eps\to0$ for $k>0$,
even though the measure of $B$ tends to infinity. Hence the
convergence is uniform. All maximizers
therefore lie near the two maxima of $g$. Lemma~\ref{disk:local}
applies near both, since $l-r=O(\eps^2)$ and the domain there
coincides with the slab. Symmetry gives the conclusion.
\end{proof}

\subsection*{Changing the thickness inside the ball}

\begin{proposition}\label{prop:fill}
Let $w_0>0$ be smooth on $\overline D$, even in each variable, with
$\partial_r w_0<0$ on $1/2\le r\le R$. In particular, on this annulus
$|\partial_s^j w_0|\le C_jw_0$ for every $j$.
Suppose that for this weight
$\nu<1/16$ in \eqref{mixed}, and that the positive first eigenfunction
has exactly two global maxima, interchanged by a coordinate reflection,
both interior and satisfying \eqref{sign}. There exists a smooth
positive $w$, equal to $w_0$ outside a disk of radius less than one,
such that for all sufficiently small $\eps>0$,
\[
 B\cup\Om(w)=B\cup\Om(w_0),
\]
whereas $\Om(w)$ satisfies \eqref{nb} and has a simple first positive
Neumann eigenvalue with a corresponding eigenfunction having exactly
two global maxima, both interior.
\end{proposition}

\begin{proof}
The assertions about the eigenpair in \eqref{mixed} persist if the
inner radius is changed to $c<1$ sufficiently close to
one. Indeed, mapping the radial intervals affinely to a fixed interval
gives smooth dependence of the simple eigenpair in $C^2$ by elliptic
regularity and the implicit function theorem. The two maxima remain
equal by symmetry. Write $\lambda_c,F_c$ for the resulting eigenpair,
with $F_c>0$ normalized in weighted $L^2$.

Use constant weight $L$ on $D_c$ and $w_0$ outside $D_c$, initially
with a jump. Let $L\to\infty$. Extending $F_c$ by zero and subtracting
its weighted average, which is $O(L^{-1})$, gives the upper bound
$\lambda_c+o(1)$ for the first positive Neumann eigenvalue on $D$.
For a corresponding eigenfunction $U_L$ of weighted squared norm one,
\[
 \|U_L\|_{H^1(D_c)}=O(L^{-1/2}),\qquad
 \left|\int_{D_c} U_L\right|=O(L^{-1})
\]
by the energy and weighted mean bounds. Its trace at $c$ tends to zero.
If the limiting mass $L\int_{D_c}U_L^2$ along a subsequence is $m$,
the limiting energy on $D_c$ is at least $m\lambda_N(D_c)$, where
$\lambda_N(D_c)$ denotes the first positive ordinary Neumann eigenvalue.
The limiting exterior energy is at least $(1-m)\lambda_c$ by
compactness, the zero trace, and weak lower semicontinuity.

Here $\lambda_N(D_c)\ge1/(8c^2)>1/16$. For instance integrate
$|u(x)-u(y)|^2\le 4c^2\int_0^1|\nabla u((1-t)x+ty)|^2\,dt$
over $D_c^2$, changing the variable with the larger coefficient.
The inverse Jacobian is at most four. Thus $m=0$, the eigenvalue
tends to $\lambda_c$, and the signed eigenfunction tends to $F_c$
outside and zero inside. Simplicity follows by orthogonality.

This convergence is uniform, with $C^2$ convergence near the peaks.
The angular difference quotient argument of Section~\ref{sec:collar}
applies since all angular weight derivatives are bounded by fixed
multiples of the weight, independently of $L$. On each side of $r=c$ the equation bounds the radial derivatives
as in Section~\ref{sec:collar}; none of these bounds involves $L$,
since the coefficient on $D_c$ is constant. Interior estimates
cover the center. Thus for fixed large $L$ the
two maxima persist with \eqref{sign}. Smooth the jump from $L$ to
$w_0$ with a nondecreasing radial cutoff on $[c-h,c+h]$,
$1/2<c-h<c+h<1$. The smoothing argument of
Section~\ref{sec:collar} preserves these conclusions for small $h$.
For the upper bound in this application one has to subtract
the mean of $U_L$ with respect to the smoothed weight.
This mean tends to zero as $h\downarrow0$.

To check \eqref{strength}, let $\zeta_h$ be the cutoff, so that
$w=L(1-\zeta_h)+\zeta_h w_0$. Take $L>\max w_0$. On the transition
interval $-w_r\ge c_1\zeta_h$ and $|w_s|\le c_2\zeta_h$ for positive
constants $c_1,c_2$. As $w_r$ is bounded for fixed $h,L$,
\eqref{strength} follows as in Section~\ref{sec:nb}. That section
gives \eqref{nb}. Uniform convergence in Section~\ref{sec:3d} and
Lemma~\ref{disk:local} applied at both maxima give two interior
maxima, equal by symmetry.

Finally, all changes occur at $r\le c+h<1$ and the two profiles
are bounded. For sufficiently small $\eps$ the changed portion
therefore lies entirely inside $B$. This proves exact equality of
the two unions with the ball, while the slab alone has thickness
at most $2L\eps$.
\end{proof}

\appendix
\section{Calculations for Figure~\ref{fig:two}}\label{app:plots}

\subsection{Panels A--C. The limiting eigenfunction}
Use $a=9.92$, $\delta=0.08$, $\beta=76\,880$. In \eqref{inner} take
$\psi(r)=S((r-0.48)/0.01)$, $\chi(r)=S((r-2.005)/0.04)-1$,
where $S(u)=(1+\exp(1/u-1/(1-u)))^{-1}$ for $0<u<1$, extended by
$0$ to the left and $1$ to the right. The limits are taken successively
in $\eps,\eta,\tau,\alpha$, each down to zero, selecting the $X$ mode
before letting $\alpha\downarrow0$. We normalize to one at $(a,0)$
in the plane. These plots describe a limit, without prescribing a
numerical value for the physical thickness.

In $r\le a$ the resulting field is $F(r,s)=g(r)\cos s$, with
$g(a)=1$ in \eqref{g}. In the collar it is the solution $U$ of
\[
 U_{rr}+(1/r+p'/p)U_r+
 r^{-2}\big(U_{ss}+2\beta\sin(2s)U_s\big)+\lambda_0 U=0,
 \qquad U(a,s)=\cos s,\quad U_r(R,s)=0.
\]
Indeed the factor $\tau$ cancels in the collar equation. For fixed
$\beta$ the radial estimate \eqref{mass} with zero inner trace
gives coercivity. Subtracting a smooth extension of the inner data
and applying elliptic estimates therefore gives smooth convergence
on the closed collar as the data and eigenvalue converge.

Shooting in \eqref{g} gives $\lambda_0\simeq0.03547528249$.
For the collar we use Chebyshev points in $r$ and the $N$ modes $\cos(ns)$,
$n=1,3,\ldots,2N-1$. The angular operator couples only frequencies $n,n\pm2$.
This avoids evaluating $\exp(-2\beta)$ in floating point.

\[
\begin{array}{rr|rr}
 \text{Radial degree}&N&U(10,0)&-U_r(a,0)\\ \hline
 16&900 &0.49789898&9.922492\\
 24&1500&0.49792170&9.922042\\
 40&3000&0.49792170&9.922042
\end{array}
\]

\subsection{Panels D and E. The two local profiles}
For D, keep $\alpha>0$ fixed and use the sharp interface of
Section~\ref{sec:collar}. Let $U_\alpha$ be the collar solution with data
$f_-(a,s)$ and eigenvalue $\lambda_-$. Set
\[
 c_\alpha=-\partial_r U_\alpha(a,0)>0,\quad
 k_\alpha=-\partial_{rr} f_-(a,0)>0,\quad
 \ell=\tau e^{-2\beta}c_\alpha/k_\alpha .
\]
Normalize $F_\tau(a,0)=1$. Flux matching gives $\partial_r F_\tau(a-,0)=-k_\alpha\ell+o(\ell)$.
The inner $C^2$ convergence and Taylor's formula yield, for $-2\le x\le0$,
\[
 \frac{F_\tau(a+\ell x,0)-1}{k_\alpha\ell^2/2}
       \longrightarrow 1-(1+x)^2 .
\]
Thus the peak lies at $a-\ell+o(\ell)$. In the limit $\alpha\downarrow0$
the ratio $c_\alpha/k_\alpha$ is about $392$, so
$\log_{10}(\ell/\tau)\simeq-66\,774.5$. For fixed $\tau$ the
smoothing interval must be chosen sufficiently small relative to
this displacement.

For E, fix the smooth profile and let
$M_\eps(z)=\max_{(y,t)\in\overline\Om,\ t=z\eps w(y)}v_\eps(y,t)$.
Put $C=-H^3T/12>0$ in the notation of Section~\ref{sec:3d}.
The completed square there gives
\[
 \frac{M_\eps(z)-M_\eps(1)}{C\eps^4}
 \longrightarrow (1-z^2)^2,\qquad -1\le z\le1 .
\]
Indeed comparison with $y=Q_\eps$ first gives
$|y-Q_\eps|=O(\eps^2)$ for a maximizing point, by strict concavity
and the transverse Taylor expansion. In the completed square take $t=z\eps w(y)$.
The quadratic form is nonpositive and is $o(\eps^4)$ for
$y=Q_\eps-z^2\eps^2H^2\nabla\log w(p)/2$. Both bounds are uniform
in $z$. Uniform convergence and the strict gap away from the
planar maximum exclude the spherical part of the boundary, so
$M_\eps(1)=\max_{\partial\Om}v_\eps$ by evenness.

For the numerical value of $C$ normalize the limiting planar
eigenfunction to have maximum one, scaling $v_\eps$ accordingly.
In the successive limits $\eta,\tau,\alpha\downarrow0$ we have
\[
 H\longrightarrow p(a),\qquad
 T\longrightarrow -p''(a)(\lambda_0-a^{-2})-p'(a)/a^3 .
\]
Thus the coefficient of $\eps^4$ in the difference between the
maximum and the largest boundary value is approximately
$4.1\cdot10^{-6}$ in this limit.

\subsection{The choice of parameters}\label{app:parameters}
For $\delta=0.08$ and $\beta=76\,880$ we use two different
supersolutions in place of $\mathcal B$ in Section~\ref{sec:collar}.
The argument applies to the slab alone.

Put $X=\sin^2s$, $Y=(r-a)/\delta$, $G=2Y-Y^2$. By
Lemma~\ref{radial}, $\lambda_0<4.67/a^2<0.048$. For small $\alpha$
and then small $\tau$ we have $\lambda_\tau<0.048$ and
\[
 F_\tau(a,s)\le 1-0.47X .
\]
Indeed $\cos s\le 1-X/2$, and near $s=0$ use evenness, normalization
and $C^2$ convergence as in \eqref{twotrace}. For functions of $r,X$ the
collar operator is
\[
 \mathcal L B=-B_{rr}-(1/r+p'/p)B_r-\lambda_\tau B
 -r^{-2}\{4X(1-X)B_{XX}+
 [2-4X+8\beta X(1-X)]B_X\}.
\]
First use $B_0=1-0.47X+0.04\delta^2G$. Then
$\mathcal L B_0\ge0.08-0.0008-0.049-0.94/a^2>0$,
using $0<1/r+p'/p<1/8$. Since $\partial_r B_0(R,s)=0$,
comparison by \eqref{mass} gives $F_\tau\le B_0$. In particular
$F_\tau<1$ on $X\ge0.01$.

On $X\le0.01$ set $K=12\,500$, $u=KX$, and put
\begin{align*}
 J(Y)&=-Y/60-Y^2/40+Y^3/30-Y^4/120,\\
 B&=1-0.35X+\delta^2\{J(Y)-0.075G(1-e^{-u})\}.
\end{align*}
Here $J''=-0.05+0.10G$, $J'(1)=0$, $J'\le0$, and
$-1/60\le J\le0$. Thus $B$ bounds the trace at $a$ from above,
$B_r(R,s)=0$, and $B\ge B_0$ on $X=0.01$, since
$0.12\cdot0.01>\delta^2(1/60+0.075+0.04)$.

To verify the differential inequality, $B_r\le0$ and $B\le1$.
The radial and zero-order terms are bounded below by
\[
 0.002-0.10G-0.15(1-e^{-u}).
\]
The angular terms are bounded below by
\[
 0.17u+0.06G e^{-u}(1.96+44u).
\]
Indeed $8\beta\cdot0.35\cdot0.99/(100K)>0.17$ and
$4(2\beta/K-1)\cdot0.99>44$.
For $0\le u\le3$, $e^{-u}(1.96+44u)\ge1.96$ by checking the
endpoints, and $1-e^{-u}\le u$. For $u\ge3$ the first angular term
alone suffices. Hence $\mathcal L B>0$.

Comparison gives $F_\tau\le B\le1$ on these sectors. Equality at
$(a,0)$ gives $\partial_r F_\tau(a+,0)\le-\delta/60<0$.
In particular $c_\alpha\ge\delta/60$ by passage to the limit.
The flux, smoothing and thickness arguments of
Sections~\ref{sec:collar}--\ref{sec:3d} now apply for sufficiently
small $\alpha$, then $\tau$, $\eta$ and $\eps$, in this order.

\section*{Acknowledgment}
Research supported in part by ISF 3240/25.

\end{document}